%% file: DH-traveling-waves.tex
\documentclass[11pt]{article}
\usepackage[margin=1in]{geometry}
\usepackage{amsmath,amssymb,amsthm,mathtools}
\usepackage{microtype}
\usepackage{graphicx}
\usepackage{subcaption}
\usepackage{xcolor}
\usepackage{tikz}
\usetikzlibrary{arrows.meta,patterns,calc}
\usepackage{enumitem}
\usepackage[normalem]{ulem}
\usepackage[hidelinks]{hyperref}
\usepackage{comment}

\newtheorem{theorem}{Theorem}[section]
\newtheorem{proposition}[theorem]{Proposition}
\newtheorem{lemma}[theorem]{Lemma}
\newtheorem{corollary}[theorem]{Corollary}
\theoremstyle{definition}
\newtheorem{definition}[theorem]{Definition}
\newtheorem{remark}[theorem]{Remark}

\newcommand{\R}{\mathbb{R}}
\newcommand{\cmax}{c_{\max}}

\colorlet{revision}{black}
\colorlet{burgersrevision}{black}

\title{A speed limit for solitary wave solutions of dispersive-hyperbolic systems}
\author{David I. Ketcheson\thanks{King Abdullah University of Science and Technology (KAUST), CEMSE Division, Thuwal, Saudi Arabia.  Email: dketch@gmail.com.  Authors listed alphabetically.} \and Giovanni Russo\thanks{University of Catania, Dept. of Mathematics and Computer Science. Email: giovanni.russo1@unict.it}}  
\date{}

\begin{document}
\maketitle

\begin{abstract}
We study solitary waves and traveling fronts in first-order hyperbolic
systems with dispersive source terms.  By adapting a theorem of Boillat and Ruggeri
that was originally formulated for hyperbolic systems with dissipative source terms,
we show that a continuous traveling wave cannot outrun the fastest
characteristics of the ambient state ahead of it.  We assume that the
wave satisfies an entropy inequality and that the entropy has a positive
definite Hessian at the ambient state.  For several systems we show that
the bound is sharp by constructing waves at the limiting speed.  These waves have
a compact leading edge, and in some cases we give explicit formulas for
their profiles.  The linearized traveling-wave equations explain why
exponential tails steepen as the speed limit is approached.  A formal
nonlinear analysis predicts how the profile meets the ambient state at
a compact edge.
\end{abstract}

\section{Background and motivation}\label{sec:intro}
Solutions of nonlinear first-order hyperbolic systems typically develop
shocks in finite time, even when the initial data is smooth.  Once shocks
form, entropy is dissipated, and in many cases the solution gradually
decays.  For instance, small-amplitude solutions of genuinely nonlinear
$2\times 2$ systems decay to a constant state
as $t\to\infty$ \cite{glimm1970decay}, and proofs of shock formation exist
for fairly general initial data in other classes of 1D systems (see e.g. \cite{john1974,liu1979}).
Essentially, shock formation is guaranteed to occur if the different characteristic
components of the solution eventually separate into simple waves.

\begin{figure}
\centering
\includegraphics[width=0.9\textwidth]{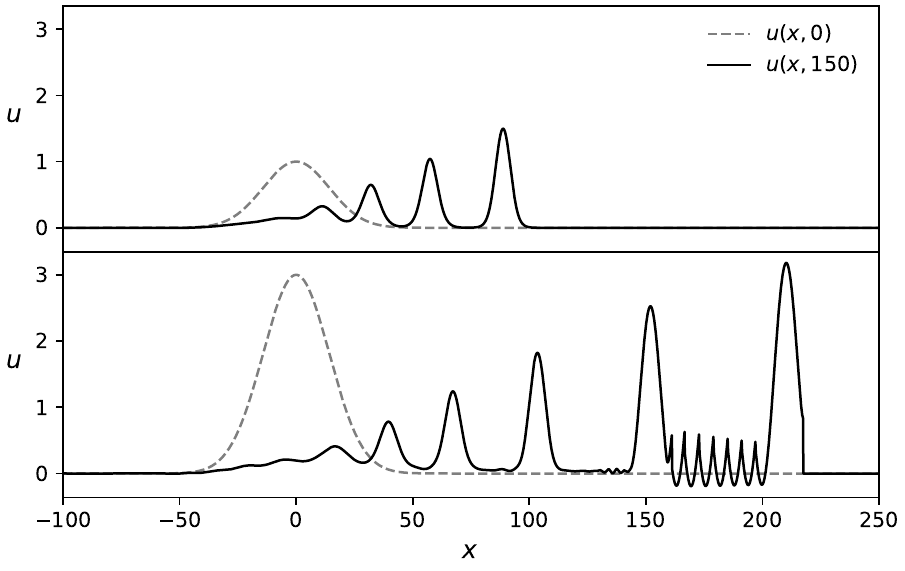}
\caption{KdVH simulations with $\tau=1$.  In the upper panel, a small initial
Gaussian hump evolves into a train of continuous solitary waves traveling
below the speed limit.  In the lower panel, the initial hump is larger and
the leading wave steepens into a shock that travels faster than $\tau^{-1/2}$.}
\label{fig:kdvh-shock}
\end{figure}

On the other hand, if some mechanism ensures that different characteristic
families continue to interact indefinitely, it is at least conceivable that
shock formation may be avoided, for some class of initial data.  This appears
to be the case in several examples of what we call \emph{dispersive-hyperbolic
systems}: first-order hyperbolic systems with non-dissipative algebraic source terms.
Most examples of such systems arise from hyperbolic relaxation; they are constructed so
that in a relaxation limit they reduce to a higher-order dispersive
equation such as the Korteweg--de Vries (KdV) \cite{besse2022perfectly,2025_kdvh}, Benjamin--Bona--Mahony \cite{gavrilyuk2022hyperbolic},
Serre--Green--Naghdi \cite{favrie2017rapid,escalante2019efficient}, or nonlinear Schr\"odinger equation
\cite{ketcheson2024approximation,2025_nlsh}.
A simple example of such a system is the hyperbolic KdV (KdVH) equations \cite{besse2022perfectly,2025_kdvh}:
\begin{subequations} \label{eq:kdvh}
\begin{align}
  u_t + u u_x + w_x & = 0, \\
  \tau v_t  - v_x & = - w, \\
  \tau w_t  + u_x & =   v.
\end{align}
\end{subequations}
The left-hand side is hyperbolic, while the algebraic source terms
on the right-hand side are skew-symmetric, which introduces dispersion.
In Figure \ref{fig:kdvh-shock} we show two solutions of this system, both
of which evolve from an initial Gaussian hump.  In the upper panel,
the hump evolves into a train of solitary waves, in a manner very similar
to a solution of KdV.  In the lower panel, the initial hump is
larger and leads to the generation of larger, faster waves.  In this case,
a shock forms at the leading edge of the rightmost wave, and that wave
radiates a train of peaked oscillations.  
The latter is not possible in KdV solutions.

Our first theoretical result, in Section~\ref{sec:theory}, helps to explain the behavior
shown in the lower panel of Figure~\ref{fig:kdvh-shock}, by showing that waves
moving faster than the characteristic speeds of the homogeneous
hyperbolic system must be discontinuous.  This result is an adaptation
of a very similar theorem due to Boillat and Ruggeri \cite{BoillatRuggeri1998}.
They assumed a (strict) dissipativity condition, so on the surface their result does not
seem to apply to the dispersive systems we study. However,
an inspection of the proof shows that it uses a weaker condition than dissipativity.
By slightly modifying their assumptions, we show that the same result holds
for KdVH and other dispersive-hyperbolic systems.  We also extend the result so
that it treats continuous (not only $C^1$) solutions.

In Section~\ref{sec:examples} we show that the bound is sharp for KdVH.
We give an explicit compactly supported wave traveling at the speed limit
and prove that every $C^1$ wave of KdVH traveling at this speed
and tending to zero ahead has a compact leading edge.  A hyperbolic relaxation
of the viscous Burgers equation exhibits similar behavior.  Its
maximum-speed front has a corner where it meets the state ahead.

In Section~\ref{sec:tails} we use the linearized equations to explain why
the exponential tails of these waves steepen at different rates as the
speed limit is approached.  At the limiting speed, a formal balance of
nonlinear transport and the source term predicts the quadratic edge of
the KdVH wave and the corner of the Burgers front.

In Section~\ref{sec:more-examples} we compare five other hyperbolic
approximations of dispersive equations.  In four of them, as in KdVH,
the solitary wave at the speed limit is a compacton.  In the fifth,
we find generalized solitary waves with periodic ripples that disappear
only at isolated speeds.


In a companion paper, we investigate a different class of systems that
exhibit similar behavior: systems whose coefficients vary
periodically in space.  In such media, initial data of moderate amplitude
often evolves into a train of solitary waves that remain continuous for all
time.  Such waves have been observed and studied in nonlinear elasticity
\cite{leveque2003,2012_ketchesonleveque_periodic}, shallow water flow over
periodic bathymetry in one \cite{2025_sw1d_homogenization} and two
\cite{2025_sw2d_homogenization} dimensions, 
compressible gas dynamics in ducts of periodically varying cross-section
\cite{busaleh2024homogenized} (see also \cite{qu2026periodic} for a
global existence result with spatially periodic initial data),
and compressible Euler equations for waves propagating on a periodic density background \cite{2025_Euler_homogenization}.  The
underlying mechanism is an effective dispersion created by reflections
from the periodic variation of the medium \cite{santosa1991dispersive},
which can balance nonlinear steepening.  Related time-periodic and
quasi-periodic continuous solutions of the Euler equations have also been
studied \cite{shefter1999quasiperiodic,temple2024time}.

\section{A speed bound for continuous traveling waves}\label{sec:theory}

\subsection{Setting and assumptions}
We consider a one-dimensional system of balance laws
\begin{equation}\label{eq:system}
  H(q)_t + G(q)_x = \Pi(q),
\end{equation}
where $q(x,t)\in\R^m$, the functions $H$, $G$ and $\Pi$ are continuously
differentiable, and $H_q$ is invertible.  Let
\begin{equation}\label{eq:AS}
  A(q) := H_q^{-1}G_q, \qquad S(q) := H_q^{-1}\Pi.
\end{equation}
We assume that the system is hyperbolic: for each
$q$, the matrix $A(q)$ has real eigenvalues and a complete set of
eigenvectors.  These eigenvalues are the characteristic speeds, and $C^1$
solutions of \eqref{eq:system} satisfy the quasilinear form
\begin{equation}\label{eq:quasilinear}
  q_t + A(q)\, q_x = S(q).
\end{equation}
We do not require $q$ to be the vector of conserved quantities.  We assume
that the system has been written in terms of the perturbation from a
distinguished \emph{ambient state}, so that the ambient state is $q=0$; in
particular $S(0)=0$, so that $q=0$ is a stationary solution.  The
ambient state is the state into which waves propagate; for instance a medium at rest,
a lake at rest, or any stationary solution of the original system.

A pair of functions $e(q)$ and $F(q)$, continuously differentiable in
$q$, is an \emph{entropy pair} for \eqref{eq:system} if
\begin{equation}\label{eq:pair}
  F_q = e_q A .
\end{equation}
For a $C^1$ solution, the chain rule, \eqref{eq:quasilinear} and \eqref{eq:pair} give
\begin{equation}\label{eq:production}
  e(q)_t + F(q)_x = \pi(q), \quad \textrm{where}
  \quad \pi := e_q S,
\end{equation}
so $\pi$ is the rate at which smooth solutions produce $e$.

Here we are interested in solutions that are continuous but not necessarily
differentiable.  For these the quasilinear form \eqref{eq:quasilinear} has no
meaning, and we use the conservation form \eqref{eq:system}.

\begin{definition}\label{def:entropysol}
Let $(e,F)$ be an entropy pair.  A continuous function $q$ on
$\R\times[0,\infty)$ is a \emph{weak solution} of \eqref{eq:system} if
\[
  \int_0^\infty\!\!\int_{\R}\Big[H(q)\cdot\varphi_t+G(q)\cdot\varphi_x+\Pi(q)\cdot\varphi\Big]\,dx\,dt=0
\]
for every $\varphi\in C_c^\infty\big(\R\times(0,\infty);\R^m\big)$.  It is an
\emph{entropy solution} for $(e,F)$ if, in addition,
\begin{equation}\label{eq:entsol}
  \int_0^\infty\!\!\int_{\R}\Big[e(q)\,\psi_t+F(q)\,\psi_x+\pi(q)\,\psi\Big]\,dx\,dt\ \ge\ 0
\end{equation}
for every nonnegative $\psi\in C_c^\infty\big(\R\times(0,\infty)\big)$, that is,
if $e(q)_t+F(q)_x\le\pi(q)$ in the sense of distributions.
\end{definition}

Here $H(q)$ stands for $H\big(q(x,t)\big)$, and similarly for the
other functions.  Condition \eqref{eq:entsol} is the usual entropy
admissibility condition, written for the pair $(e,F)$.

\begin{lemma}\label{lem:lipschitz}
Let $(e,F)$ be an entropy pair, and let $q$ be a locally Lipschitz continuous
weak solution of \eqref{eq:system}.  Then $q$ satisfies
\eqref{eq:quasilinear} almost everywhere, and it is an entropy solution, with
equality in \eqref{eq:entsol}.
\end{lemma}

\begin{proof}
The functions $H(q)$, $G(q)$, $e(q)$ and $F(q)$ are locally
Lipschitz, so their distributional derivatives are the derivatives that exist
almost everywhere 
(Rademacher's theorem, see, for instance, \cite[Section 5.8]{Evans2010}).
At a point where $q$ is
differentiable, which is almost every point, the chain rule gives
$H(q)_t+G(q)_x-\Pi=H_q\big(q_t+Aq_x-S\big)$.  The left side
vanishes almost everywhere because $q$ is a weak solution, and $H_q$ is
invertible, so \eqref{eq:quasilinear} holds almost everywhere.  At the same
points \eqref{eq:production} holds, since its derivation used only the chain
rule and \eqref{eq:quasilinear} at one point.  Integrating
$e(q)_t+F(q)_x=\pi$ against $\psi$ gives equality in
\eqref{eq:entsol}.
\end{proof}

We make the following assumptions.  The first two say that the system has a
nonnegative entropy (which in our examples is a relative mechanical energy)
that vanishes only at the ambient state, and that continuous entropy
solutions do not produce it.

\begin{enumerate}[label=(A\arabic*)]
\item \label{A1} \textbf{Positive entropy.}  There exists a function 
  $e(q)\ge 0$ with $e(q)=0$ if and only if $q=0$.
\item \label{A2} \textbf{Entropy inequality.}  There exists an entropy flux
  $F(q)$ with $F(0)=0$ such that $(e,F)$ is an entropy pair and
  every continuous entropy solution of \eqref{eq:system} for $(e,F)$ satisfies
  \begin{equation}\label{eq:entropy}
    e(q)_t + F(q)_x \le 0
  \end{equation}
  in the sense of distributions.
\item \label{A4} \textbf{Local flux bound.}  There is a speed $c_*$ with the
  following property: for every $\delta>0$ there exists $r_\delta>0$ such that\footnote{
  Here we take $|\cdot|$ as the Euclidean norm, but any norm can be adopted due to norm equivalence.}
  \begin{equation}\label{eq:fluxbound}
    |q|\le r_\delta \quad\Longrightarrow\quad F(q)\le (c_*+\delta)\,e(q).
  \end{equation}
\end{enumerate}

Assumption~\ref{A4} is the heart of the matter.  It says that small
perturbations of the ambient state cannot carry entropy to the right faster
than speed $c_*$.  This assumption is justified in
Section~\ref{sec:convex}, where we show that if the Hessian of the entropy at the ambient state is positive definite, then
\ref{A4} holds with $c_*$ equal to the largest characteristic speed of the
ambient state.  

Assumption~\ref{A2} can be checked directly from the system.  Every entropy
solution satisfies $e(q)_t+F(q)_x\le\pi$, so \ref{A2} holds whenever
\begin{equation}\label{eq:pineg}
  \pi = e_qS\le 0 \qquad\text{for all } q .
\end{equation}
In the conservative case $\pi\equiv0$, which covers all of our examples except
the hyperbolized Burgers equation \eqref{eq:hb}, \ref{A2} holds automatically,
and the entropy solutions are the weak solutions that satisfy
$e(q)_t+F(q)_x\le0$.  By Lemma~\ref{lem:lipschitz}, Lipschitz
solutions satisfy $e(q)_t+F(q)_x=\pi$.

Next we define the waves we consider.  As in Section~\ref{sec:examples},
we write $c$ for the speed of a traveling wave and $\xi=x-ct$ for the
coordinate that moves with it.

\begin{definition}\label{def:localized-tw}
A \emph{traveling wave localized to the right} with speed $c\in\R$ is a continuous
entropy solution of \eqref{eq:system}, for the entropy pair of \ref{A2}, of
the form $q(x,t)=\hat q(x-ct)$, where the profile $\hat q:\R\to\R^m$ is not
identically zero and tends to the ambient state ahead of the wave:
\begin{equation}\label{eq:localization}
  \lim_{\xi\to+\infty}\hat q(\xi)=0 .
\end{equation}
\end{definition}

A similar symmetric definition can be given for traveling waves
localized to the left.

Nothing is assumed about $\hat q(\xi)$ as $\xi\to-\infty$.  The definition
therefore includes solitary waves, which return to the ambient state behind
them, fronts, which connect it to a different state, and waves with any
other behavior behind them.

\subsection{The main theorem}

\begin{theorem}[Speed limit for traveling waves]\label{thm:main}
Assume \ref{A1}, \ref{A2} and \ref{A4}.  Then every localized traveling
wave has speed $c\le c_*$.
\end{theorem}

The idea of the proof is as follows.  By \ref{A2}, entropy can be
dissipated but not produced, so the flux of entropy through a point that
moves with the wave cannot increase from the back of the wave to the front.
This flux vanishes far ahead of the wave, so it is nonnegative everywhere.
On the other hand, by \ref{A4}, small perturbations of the ambient state
cannot carry entropy forward faster than $c_*$, so if $c>c_*$ the flux is
negative wherever $\hat q$ is small but nonzero.  A continuous profile that
is not identically zero must take such values at its leading edge.

\begin{proof}
Let $q(x,t)=\hat q(x-ct)$ be a localized traveling wave, and let
\[
  \Psi(\xi):=F\big(\hat q(\xi)\big)-c\,e\big(\hat q(\xi)\big).
\]
This is the rate at which entropy crosses the point $x=\xi+ct$, which moves
with the wave, from behind it to ahead of it.  The function $\Psi$ is
continuous.

\emph{Step 1: $\Psi$ is nonincreasing.}  Let $\chi\in C_c^\infty(\R)$ and
$\beta\in C_c^\infty\big((0,\infty)\big)$ be nonnegative, with
$\int\beta\,dt=1$.  The function $\vartheta(x,t):=\chi(x-ct)\,\beta(t)$ is
nonnegative and has compact support in $\R\times(0,\infty)$, so \ref{A2}
gives
\[
  \iint\Big[e(q)\,\vartheta_t+F(q)\,\vartheta_x\Big]\,dx\,dt\ \ge\ 0 .
\]
In the variables $(\xi,t)=(x-ct,t)$ we have
$\vartheta_t=-c\,\chi'(\xi)\beta(t)+\chi(\xi)\beta'(t)$ and
$\vartheta_x=\chi'(\xi)\beta(t)$, while $e(q)$ and $F(q)$ depend only on $\xi$.
After the change of variables $(x,t)\mapsto(\xi,t)=(x-ct,t)$, whose Jacobian is $1$, the integral becomes
\[
\int_{\mathbb R} d\xi \int_0^\infty dt\,\Bigl[\Psi(\xi)\,\chi'(\xi)\,\beta(t)
  + e\bigl(\hat q(\xi)\bigr)\,\chi(\xi)\,\beta'(t)\Bigr] \;\ge\; 0 .
\]
The term containing $\beta'$ vanishes after integration in $t$, so
\begin{equation}\label{eq:Psi-weak}
  \int_{\R}\Psi(\xi)\,\chi'(\xi)\,d\xi\ \ge\ 0
\end{equation}
for every nonnegative $\chi\in C_c^\infty(\R)$.  Now fix $a<b$, let
$\rho_\varepsilon$ be a standard mollifier supported in
$[-\varepsilon,\varepsilon]$, and take
$\chi(\xi)=\int_a^b\rho_\varepsilon(\xi-y)\,dy$, which is nonnegative,
smooth and compactly supported, with
$\chi'(\xi)=\rho_\varepsilon(\xi-a)-\rho_\varepsilon(\xi-b)$.  Then
\eqref{eq:Psi-weak} reads
\[
  \int_{\R}\Psi(\xi)\,\rho_\varepsilon(\xi-a)\,d\xi\ \ge\
  \int_{\R}\Psi(\xi)\,\rho_\varepsilon(\xi-b)\,d\xi .
\]
As $\varepsilon\to0$ the two sides tend to $\Psi(a)$ and $\Psi(b)$, because
$\Psi$ is continuous.  Hence $\Psi(b)\le\Psi(a)$.

\emph{Step 2: $\Psi\ge0$.}  The functions $e$ and $F$ are continuous and
vanish at $q=0$ by \ref{A1} and \ref{A2}, so \eqref{eq:localization} gives
$\Psi(\xi)\to0$ as $\xi\to+\infty$.  Since $\Psi$ is nonincreasing,
$\Psi(\xi)\ge0$ for every $\xi$.

\emph{Step 3: if $c>c_*$, the profile takes no small nonzero values.}
Suppose that $c>c_*$.  Choose $\delta>0$ with $c_*+\delta<c$, and let
$r_\delta$ be the radius that \ref{A4} gives for this $\delta$.  If
$|\hat q(\xi)|\le r_\delta$, then Step~2, \ref{A4} and \ref{A1} give
\[
  0\ \le\ \Psi(\xi)\ \le\ \big(c_*+\delta-c\big)\,e\big(\hat q(\xi)\big)\ \le\ 0 ,
\]
so $e\big(\hat q(\xi)\big)=0$, and $\hat q(\xi)=0$ by \ref{A1}.  Thus
$|\hat q(\xi)|\notin(0,r_\delta]$ for every $\xi$.

\emph{Step 4: conclusion.}  Suppose again that $c>c_*$.  Since
$\hat q\not\equiv0$, there is a point $\xi_1$ with $\hat q(\xi_1)\ne0$.
Let $r:=\min\big(|\hat q(\xi_1)|,r_\delta\big)>0$.  By
\eqref{eq:localization} there is a point $\xi_2$ with $|\hat q(\xi_2)|<r$.
The function $|\hat q|$ is continuous, so by the intermediate value theorem
it takes the value $r$ somewhere in the closed interval between $\xi_1$ and
$\xi_2$.  Since $0<r\le r_\delta$, this contradicts Step~3.  Hence
$c\le c_*$.
\end{proof}

Condition \eqref{eq:localization} is used in Steps~2 and~4.  The proof
needs neither differentiability of $\hat q$ nor integrability of
$e(\hat q)$, but continuity of $\hat q$ is essential in Step~4: a
discontinuous profile can jump from the ambient state ahead to a large state
behind without taking small nonzero values.  Indeed, when $c_*$ is the
largest characteristic speed of the ambient state
(Lemma~\ref{lem:convex}), a Lax shock of the fastest characteristic family
travels into the ambient state faster than $c_*$.

Applying Theorem~\ref{thm:main} to the system with $x$ replaced by $-x$
gives the corresponding bound for waves that tend to the ambient state
behind them, $\hat q(\xi)\to0$ as $\xi\to-\infty$: under the hypotheses of
Corollary~\ref{cor:main}, such waves have $c\ge\lambda_{\min}(A_0)$, where
$A_0:=A(0)$.

\begin{remark}[Relation to the theorem of Boillat and Ruggeri]\label{rem:BR}
Boillat and Ruggeri \cite{BoillatRuggeri1998} proved that a $C^1$ shock
structure, that is, a traveling wave connecting two equilibrium states,
cannot travel faster than the largest characteristic speed of the
equilibrium state ahead of it.  Theorem~\ref{thm:main} contains their
result, with their dissipativity assumption replaced by a weaker one, and
extends it to continuous profiles.  To see this, take the state ahead as the
ambient state $q=0$.  Boillat and Ruggeri assume an entropy pair
$(\eta,\zeta)$ for \eqref{eq:system} such that $\eta$ is a convex function
of the densities $H$ with positive definite Hessian.  They use the main
field $\mu(q):=\eta_q(q)\,H_q(q)^{-1}$, which satisfies
\[
  d\eta=\mu\,dH,\qquad d\zeta=\mu\,dG,\qquad \Sigma:=\eta_qS=\mu\cdot\Pi ;
\]
these are relations~(4) of \cite{BoillatRuggeri1998}, where $\mu$, $H$, $G$,
$\Pi$, $\eta$ and $\zeta$ are written $\mathbf u'$, $\mathbf F$,
$\mathbf F^in_i$, $\mathbf f$, $h$ and $h^in_i$ for a plane wave with unit
normal $n$.  Their proof uses the entropy relative to the state ahead,
\begin{equation}\label{eq:relentropy}
  e(q):=\eta(q)-\eta(0)-\mu_0\cdot\big(H(q)-H(0)\big),\qquad
  F(q):=\zeta(q)-\zeta(0)-\mu_0\cdot\big(G(q)-G(0)\big),
\end{equation}
where $\mu_0:=\mu(0)$.  Since $e_q=(\mu-\mu_0)H_q$ and
$F_q=(\mu-\mu_0)G_q=e_qA$, this is again an entropy pair, and its production
is $\pi=(\mu-\mu_0)\cdot\Pi$.  It satisfies our assumptions as follows.
\begin{itemize}
\item \ref{A1} holds because, regarded as a function of $H$, $e$ is the
  difference between the strictly convex function $\eta$ and its tangent
  plane at the state ahead.
\item \ref{A4} holds with $c_*=\lambda_{\max}(A_0)$, by
  Lemma~\ref{lem:convex} (given enough smoothness), since
  $e_{qq}(0)=H_q(0)^T\mu_q(0)$ is positive definite.  This is the content of
  eqs.~(32)--(34) of \cite{BoillatRuggeri1998}.
\item \ref{A2} holds if $\pi\le0$ (see \eqref{eq:pineg}), that is, if
  \begin{equation}\label{eq:relprod}
    \big(\mu(q)-\mu_0\big)\cdot\Pi(q)\ \le\ 0 \qquad\text{for all } q .
  \end{equation}
  This is inequality~(17) of \cite{BoillatRuggeri1998}.  Boillat and
  Ruggeri obtain it from $\Sigma\le0$ together with a strict dissipativity
  condition (their eq.~(11)): $\Pi$ vanishes in some of the equations, which
  are conservation laws, and the Jacobian of the remaining components of
  $\Pi$ with respect to the corresponding components of $\mu$ has negative
  definite symmetric part.  They use this condition only to show that
  $\mu_0\cdot\Pi(q)=0$ for all $q$ (the Lemma on p.~289 of
  \cite{BoillatRuggeri1998}), which together with $\Sigma\le0$ gives
  \eqref{eq:relprod}.  Inequality \eqref{eq:relprod} is weaker: it also
  holds when $\Sigma\equiv0$ and $\mu_0\cdot\Pi\equiv0$, a case that their
  eq.~(11) excludes, because it makes $\Sigma$ strictly negative at
  nonequilibrium states near the ambient state.  KdVH is an example
  (Section~\ref{sec:examples}): there $\mu=(u,\tau v,\tau w)$, $\mu_0=0$ and
  $\Sigma\equiv0$.
\end{itemize}
Boillat and Ruggeri consider $C^1$ profiles, which are entropy solutions by
Lemma~\ref{lem:lipschitz}; Theorem~\ref{thm:main} also applies to profiles
that are only continuous, such as the corner wave \eqref{eq:corner} of the
hyperbolized Burgers equation.  Neither proof uses the state behind the
wave.  Steps~1--3 of our proof correspond to eqs.~(30), (31) and
(32)--(34) of \cite{BoillatRuggeri1998}; Step~1 uses the weak form of the
equations instead of differentiating along the profile, and Step~4 makes
explicit the last step of their argument, in which (34) is applied at states
of the profile near the state ahead.
\end{remark}

\subsection{Why the flux bound follows from a convex entropy}\label{sec:convex}
We now show that the local flux bound \ref{A4} is a consequence of the existence of an
entropy whose Hessian at the ambient state is positive definite, with $c_*$ equal to the largest characteristic
speed of the ambient state.  This is essentially the observation that a
convex entropy symmetrizes the system \cite{Dafermos2016}, combined with a
Rayleigh quotient bound.  As usual, we assume propagation in the positive
$x$ direction.

\begin{lemma}\label{lem:convex}
Suppose that \eqref{eq:system} has an entropy pair $(e,F)$ satisfying
\ref{A1}, with $F(0)=0$.
Suppose also that $e$ and $F$ are three-times continuously differentiable
in $q$, and 
the Hessian $M := e_{qq}(0)$ is positive definite.
Then \ref{A4} holds with
\begin{align} \label{cstardef}
  c_* := \lambda_{\max}\big(A_0\big),
\end{align}
where $A_0:=A(0)$.
\end{lemma}

\begin{proof}

Since $e\ge 0$ has a minimum at $q=0$, we have $e(0)=0$ and
$e_q(0)=0$, and then \eqref{eq:pair} gives $F_q(0)=0$.
Differentiating \eqref{eq:pair} once more and evaluating at $q=0$ (where
$e_q$ vanishes) gives
\[
  F_{qq}(0) = M A_0.
\]
Since $F_{qq}$ is symmetric, so is $MA_0$.  This means that $A_0$ is
self-adjoint with respect to the inner product $\langle p,q\rangle_M := p^T
M q$, and therefore its eigenvalues are real and
\begin{equation}\label{eq:rayleigh}
  q^T M A_0 q \le \lambda_{\max}(A_0)\, q^T M q \qquad\text{for all } q.
\end{equation}
To see this directly, note that 
\[
    q^T M A_0 q = q^T M^{1/2} M^{1/2} A_0 M^{-1/2} M^{1/2} q
    = q^T M^{1/2} \tilde A_0 M^{1/2}q
    = X^T\tilde A_0X\le \lambda_{\max}(A_0)\, q^T M q,
\]
where $\tilde A_0:= M^{1/2}A_0M^{-1/2}
= M^{-1/2}MA_0M^{-1/2}$ is symmetric
and similar to $A_0$, and we apply the usual Rayleigh quotient bound to $\tilde A_0$
with $X = M^{1/2} q$.
Now Taylor expansion about $q=0$ gives
\[
  e(q) = \tfrac12 q^T M q + R_e, \qquad
  F(q) = \tfrac12 q^T M A_0 q + R_F,
\]
with $|R_e|,|R_F|\le C|q|^3$ for $|q|\le r_0$, where $r_0>0$ is fixed and $C>0$
depends on bounds for the third derivatives of $e$ and $F$ on the ball
$|q|\le r_0$.  By \eqref{eq:rayleigh},
$\tfrac12 q^TMA_0q\le c_*\,\tfrac12 q^TMq=c_*\,(e-R_e)$, so
\[
  F(q)\ \le\ c_*\,e(q)-c_*R_e+R_F\ \le\ c_*\,e(q)+C\big(1+|c_*|\big)|q|^3 .
\]
Let $h>0$ be the smallest eigenvalue of $M$, so that $q^TMq\ge h|q|^2$.
Finally, for $|q|$ small enough we have
$e \ge \tfrac12 h|q|^2 - C|q|^3 \ge \tfrac14 h|q|^2$, 
for $|q|\leq h/(4C)$, so
$|q|^3 \le (4/h)\,|q|\,e$. Thus
\begin{equation}
    \label{eq:ineq3}
  F(q) \le \big(c_* + C'|q|\big)\, e(q)
\end{equation}
for small $|q|$, with $C'=4C(1+|c_*|)/h$.  Given $\delta>0$, and making use of the two last inequalities above and of Eq.(\ref{eq:ineq3}), we choose
$r_\delta = \min(r_0, h/(4C), \delta/C')$.
\end{proof}

Lemma~\ref{lem:convex} shows that the flux bound \ref{A4} need not be
assumed separately: it is a consequence of an entropy whose Hessian at the ambient state is positive definite.
Likewise, \ref{A2} holds whenever 
the production $\pi$ of the entropy pair is nonpositive.
Thus
Theorem~\ref{thm:main} holds with \ref{A2} and \ref{A4} replaced by the
hypotheses of Lemma~\ref{lem:convex} and $\pi\le 0$.

\begin{corollary}\label{cor:main}
Suppose the system \eqref{eq:system} has an entropy pair satisfying the
hypotheses of Lemma~\ref{lem:convex} and $\pi\le 0$.  Then every
localized traveling wave has speed no greater than
the largest characteristic speed $c_*$ of the ambient state.
\end{corollary}

\subsection{Hyperbolicity alone is not enough}\label{sec:counterexample}

It is natural to ask whether the convex entropy is really needed, or whether
hyperbolicity alone implies that localized waves cannot be faster than every
characteristic speed.  The following example shows that the entropy
hypothesis cannot simply be dropped.  Consider the semilinear system
\begin{equation}\label{eq:counter}
  u_t = -2v, \qquad v_t + v_x = -u + u^3.
\end{equation}
This system is strictly hyperbolic with characteristic velocities $0$ and $1$.
Nevertheless, it has a smooth localized traveling wave with speed $2$.  To
see this, let $U(z) := \sqrt{2}\,\mathrm{sech}\, z$, which satisfies
$U'' = U - U^3$, and set
\[
  u(x,t) = U(x-2t), \qquad v(x,t) = U'(x-2t).
\]
Then $u_t = -2U' = -2v$ and $v_t + v_x = -2U''+U'' = -U+U^3$, so
\eqref{eq:counter} is satisfied.  The wave decays exponentially in both
directions and travels at twice the largest characteristic speed.

The system \eqref{eq:counter} even has a conserved entropy-like quantity,
\[
  e_c = v^2 - \tfrac12 u^2 + \tfrac14 u^4, \qquad F_c = v^2,
  \qquad (e_c)_t + (F_c)_x = 0,
\]
but $e_c$ is not positive near the zero state; its Hessian there is
$\mathrm{diag}(-1,2)$.  Correspondingly, the zero state is linearly unstable:
the linearized system has growing Fourier modes for wavenumbers 
$|k|<2\sqrt{2}$. To see this, look for a solution of the form 
$u=u_0\exp(i(kx-\omega t))$, $v=v_0\exp(i(kx-\omega t))$
for the equations linearized around the origin. Obtain the system $-i\omega u_0 = -2 v_0$, $i(k-\omega)v_0 = -u_0$. Compatibility for the solution of the homogeneous system provides the dispersion relation $\omega^2-k\omega+2=0$, which has real roots only if $k^2-8\geq 0$.
Along the wave the ratio of flux to entropy is exactly $2$.  To see this,
multiply $U''=U-U^3$ by $U'$ and integrate, using that $U$ and $U'$ vanish at
infinity, to get $(U')^2 = U^2 - \frac12 U^4$.  Then
$e_c = \frac12 U^2 - \frac14 U^4$ and $F_c = (U')^2 = 2e_c$.  So the
``entropy'' is carried at speed $2$, which is precisely what assumption
\ref{A4} forbids.

\section{Two detailed examples}\label{sec:examples}
In this section, we illustrate the foregoing theory through analysis of
traveling waves for two systems.

\subsection{The hyperbolic viscous Burgers equation}
\input{hyperbolized_burgers_tw_revised}

\subsection{The hyperbolic KdV equation}\label{sec:kdvh}

First we consider a hyperbolic approximation of the KdV equation \cite{besse2022perfectly,2025_kdvh}:
\begin{equation}
  u_t + u u_x + w_x = 0, \qquad
  \tau v_t  - v_x = - w, \qquad
  \tau w_t  + u_x =  v,    
\end{equation}
where $\tau>0$ is the relaxation parameter.  Formally, as $\tau\to 0$ we have
$v\to u_x$ and $w\to v_x \to u_{xx}$, so that the first equation becomes the
KdV equation $u_t + uu_x + u_{xxx}=0$.  The system has the form
\eqref{eq:system} with $q=H=(u,v,w)$, $G=(u^2/2+w, -v/\tau,u/\tau)$ and $\Pi=(0,-w/\tau,v/\tau)$ so that
\[
  A(q) = \begin{pmatrix} u & 0 & 1 \\ 0 & -1/\tau & 0 \\ 1/\tau & 0 & 0\end{pmatrix},
  \qquad
  S(q) = \begin{pmatrix} 0 \\ -w/\tau \\ v/\tau \end{pmatrix}.
\]
The eigenvalues of $A(q)$ are $-1/\tau$, and $\lambda_\pm = (u\pm\sqrt{u^2+4/\tau})/2$.
At the zero state the characteristic velocities are $-1/\tau$ and
$\pm\tau^{-1/2}$, so the largest characteristic velocity is
$ \cmax = \tau^{-1/2}$.

A direct calculation shows that smooth (or Lipschitz) solutions of
\eqref{eq:kdvh} satisfy $e_t+F_x=0$ with
\begin{equation}\label{eq:kdvh-energy}
  e = \tfrac12\left(u^2 + \tau v^2 + \tau w^2\right), \qquad
  F = \tfrac13 u^3 + uw - \tfrac12 v^2.
\end{equation}
This energy is a strictly convex function of $q$ and vanishes only at
$q=0$.  We could now appeal to Lemma~\ref{lem:convex}, but here the flux bound is
easily verified directly.  
From $(u-w\sqrt{\tau})^2\geq0$ and the definition of $e$, 
it follows that $|uw|\le (u^2+\tau w^2)/(2\sqrt{\tau})\le
e/\sqrt{\tau}$ and $u^2\le 2e$, so
\[
  F \le \tau^{-1/2} e + \tfrac13|u|^3 \le \left(\tau^{-1/2} + \tfrac23 |u|\right) e.
\]
Thus \ref{A4} holds with $c_* = \tau^{-1/2}$ and $r_\delta = 3\delta/2$,
since $|u|\leq |q|$.

Theorem~\ref{thm:main} gives:
\begin{corollary}\label{cor:kdvh}
Every traveling wave of \eqref{eq:kdvh} that
is a continuous entropy solution and decays to zero ahead of the wave has velocity
$c\le\tau^{-1/2}$.
\end{corollary}

As $\tau\to 0$ the bound tends to infinity, consistent with the fact that
KdV solitons can have any speed.  For fixed $\tau$, the bound is consistent
with the observation in \cite{2025_kdvh} that the smooth right-going solitary
waves of KdVH (homoclinic orbits of the traveling-wave ODE) exist only for
$0<c<\tau^{-1/2}$.  Note, however, that Corollary~\ref{cor:kdvh} is a
stronger statement: it applies to all traveling waves that are merely
continuous, and also to solutions that are localized only ahead of the wave.

\subsection{Numerical experiment}\label{sec:kdvh-numeric}
Figure~\ref{fig:kdvh-shock} shows two experiments for KdVH with $\tau=1$.
The numerical methods and grid spacings are described in
Section~\ref{sec:kdvh-methods}.  In each experiment the initial condition
is a positive hump on a zero background,
\begin{align*}
u(x,0) & = U_0 \exp(-(x/20)^2) &
v(x,0) & = \partial_x u(x,0) &
w(x,0) & = \partial_x v(x,0).
\end{align*}
For $U_0=1$ the hump evolves into a train of smooth solitary waves,
each moving at less than $\cmax=1$.  For $U_0=3$ the leading pulse
travels faster than $\cmax$ and develops a shock at its leading edge.
It also appears to radiate a quasi-periodic train of peaked waves at its
trailing edge.

\subsection{A traveling wave at the maximum speed}\label{sec:kdvh-compacton}

\begin{figure}
\centering
\includegraphics[width=0.75\textwidth]{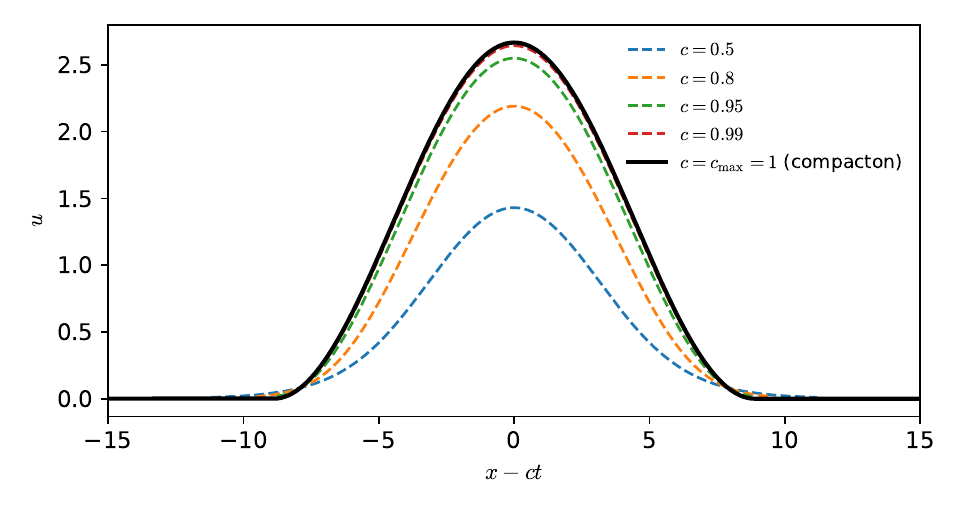}
\caption{Solitary waves of KdVH with $\tau=1$, for which $\cmax=1$.  As
the speed $c$ approaches $\cmax$, the waves grow in amplitude and their
tails steepen.  The solid black line shows the compacton
\eqref{eq:compacton} at the limiting speed.}
\label{fig:kdvh}
\end{figure}

Consider a $C^1$ traveling wave of KdVH that tends to zero as
$\xi=x-ct\to+\infty$.  Integrating the first equation of \eqref{eq:kdvh}
and substituting into the other two gives
\begin{equation}\label{eq:kdvh-tw}
  w=cu-\tfrac12u^2,\qquad
  v=(1-c^2\tau+c\tau u)\,u',\qquad
  (1+c\tau)v'=w .
\end{equation}
At $c=\cmax=\tau^{-1/2}$ the coefficient of $u'$ vanishes at the
ambient state.  In this case $v=\sqrt\tau\,uu'$ and the equations
admit the compactly supported solution
\begin{equation}\label{eq:compacton}
  u(x,t) = \begin{cases}
    \dfrac{8c}{3}\cos^2\!\big(k(x-ct)\big) & |x-ct|\le \pi/(2k), \\[1ex]
    0 & \text{otherwise},
  \end{cases}
  \qquad c = \tau^{-1/2},
\end{equation}
where $k=(16\sqrt\tau\,(1+\sqrt\tau))^{-1/2}$ and $v,w$ are given by
\eqref{eq:kdvh-tw}.  At either edge of the support, $u$ and $u'$ vanish
and $u''$ jumps.  All three fields are continuously differentiable and
satisfy \eqref{eq:kdvh} classically everywhere.  Thus the bound in
Corollary~\ref{cor:kdvh} is sharp.  Figure~\ref{fig:kdvh} compares this
compacton with solitary waves of lower speed.

The compact edge is a necessary feature of KdVH waves at this speed.

\begin{proposition}[KdVH waves at the speed limit]\label{prop:tl-kdvh}
Let $(u,v,w)$ be a nontrivial $C^1$ traveling wave of KdVH with
$c=\cmax=\tau^{-1/2}$ that tends to zero as $\xi\to+\infty$.
Then $u\ge0$ and the wave vanishes on a half-line $[\xi_0,\infty)$.
At the smallest such $\xi_0$,
\[
  u(\xi)=\frac{(\xi_0-\xi)^2}{6\tau(1+\sqrt\tau)}
                +O\big((\xi_0-\xi)^4\big)
  \qquad(\xi\uparrow\xi_0).
\]
If the wave also tends to zero as $\xi\to-\infty$, it has compact support.
\end{proposition}

\begin{proof}
The energy conservation law \eqref{eq:kdvh-energy} gives
$(F-ce)'=0$, so $F-ce=0$ by the limit ahead.  Substitution of
$w=cu-u^2/2$ gives
\[
  \tfrac12(1+\sqrt\tau)v^2
     =\sqrt\tau\,u^3\Big(\frac c3-\frac u8\Big).
\]
Thus $0\le u\le 8c/3$, and $v=w=0$ wherever $u=0$.
The compacton \eqref{eq:compacton} traces the entire part of this curve
with $u>0$ in the $(u,v)$ plane, with $v>0$ on the rising side and
$v<0$ on the falling side.  On $u>0$ the system
\[
  u'=\frac{v}{\sqrt\tau\,u},\qquad
  v'=\frac{cu-u^2/2}{1+\sqrt\tau}
\]
is smooth.  By uniqueness, on each connected component of $\{u>0\}$
the profile coincides with a translate of \eqref{eq:compacton} from
one zero to the next.  Each pulse has width $\pi/k$ and height $8c/3$.
Since $u$ tends to zero ahead, there must be a rightmost pulse.
Expanding it at its right edge gives the stated formula.
The same argument at the other end proves the final assertion.
\end{proof}

\subsection{Numerical details for KdVH}\label{sec:kdvh-methods}

\paragraph{Discretization.}
All KdVH simulations use $\tau=1$.  The system \eqref{eq:kdvh} is written as
the balance law
\[
  \begin{pmatrix} u\\ v\\ w\end{pmatrix}_t
  + \begin{pmatrix} u^2/2+w\\ -v/\tau\\ u/\tau\end{pmatrix}_x
  = \begin{pmatrix} 0\\ -w/\tau\\ v/\tau\end{pmatrix},
\]
and solved with SharpClaw.
The fluxes at cell interfaces are given by the HLL approximate Riemann
solver \cite{harten1983upstream}.  Its wave speed estimates are the smallest
and largest characteristic speeds, $-1/\tau$ and
$\big(u\pm\sqrt{u^2+4/\tau}\big)/2$, over the two states.  Boundary conditions
are zero-order extrapolation.

\paragraph{Figure~\ref{fig:kdvh-shock}.}
The domain is $-100\le x\le 250$, with $5000$ cells ($\Delta x=0.07$) for
$U_0=1$ and $20000$ cells ($\Delta x=0.0175$) for $U_0=3$, and the final time
is $t=150$.  The initial data are those of Section~\ref{sec:kdvh-numeric},
$u(x,0)=U_0e^{-(x/20)^2}$, $v(x,0)=\partial_x u(x,0)$ and
$w(x,0)=\partial_x^2 u(x,0)$, evaluated exactly.

\paragraph{Figure~\ref{fig:kdvh}.}
The solitary-wave profiles are computed by numerical quadrature of the first
integral of the traveling-wave equations: the profile is computed as the
inverse function $\xi(u)$, integrated outward from the crest.

\section{Steepening and compactness of the leading edge}\label{sec:tails}

\begingroup\color{revision}
The Burgers front and the KdVH solitary wave both approach the ambient
state exponentially for $c<\cmax$ and reach it at a finite point for
$c=\cmax$.  What happens to the exponential tail as $c\uparrow\cmax$?
For a tail proportional to $e^{-\kappa\xi}$, the amplitude falls by a
factor of $e$ over a distance $1/\kappa$.  We show in this section that
\emph{the decay rate $\kappa$ tends to infinity}, so this distance
shrinks to zero.  The maximum slope of the profile can remain bounded,
as it does for the Burgers front.

\subsection{Steepening of the Burgers and KdVH waves}\label{sec:tails-examples}

{\color{burgersrevision}Fix the parameters of each system.  Linearizing
\eqref{eq:ode} and \eqref{eq:kdvh-tw} about the zero state and
eliminating $v$ and $w$ for KdVH gives}
\begin{align*}
  {\color{burgersrevision}(\varepsilon-\tau c^2)u'}&{\color{burgersrevision}=-cu}
    &&\text{for Burgers},\\
  (1+c\tau)(1-c^2\tau)u''&=cu
    &&\text{for KdVH}.
\end{align*}
In both equations the coefficient of the highest derivative vanishes
linearly as $c\uparrow\cmax$.  This derivative is of first order for
Burgers and of second order for KdVH.
{\color{burgersrevision}Substituting $u=e^{-\kappa\xi}$ gives
$\kappa=c/(\varepsilon-\tau c^2)$ for Burgers.  Factoring out
$\cmax-c$ in both cases gives}
\begin{align}
  (\cmax-c)\kappa
    &={\color{burgersrevision}\frac{c}{\tau(\cmax+c)}}
      &&\text{for Burgers,}\qquad {\color{burgersrevision}\cmax=\sqrt{\varepsilon/\tau}},\label{eq:tl-burgers}\\
  (\cmax-c)\kappa^2
    &=\frac{c}{\tau(1+c\tau)(\cmax+c)}
      &&\text{for KdVH,}\qquad \cmax=\tau^{-1/2}.\label{eq:tl-kdvh}
\end{align}
Both right-hand sides tend to positive constants.  Thus $\kappa$ grows
like $(\cmax-c)^{-1}$ for Burgers and like $(\cmax-c)^{-1/2}$ for KdVH
(Figure~\ref{fig:tails}(a)).

\begin{figure}[t]
\centering
\includegraphics[width=\textwidth]{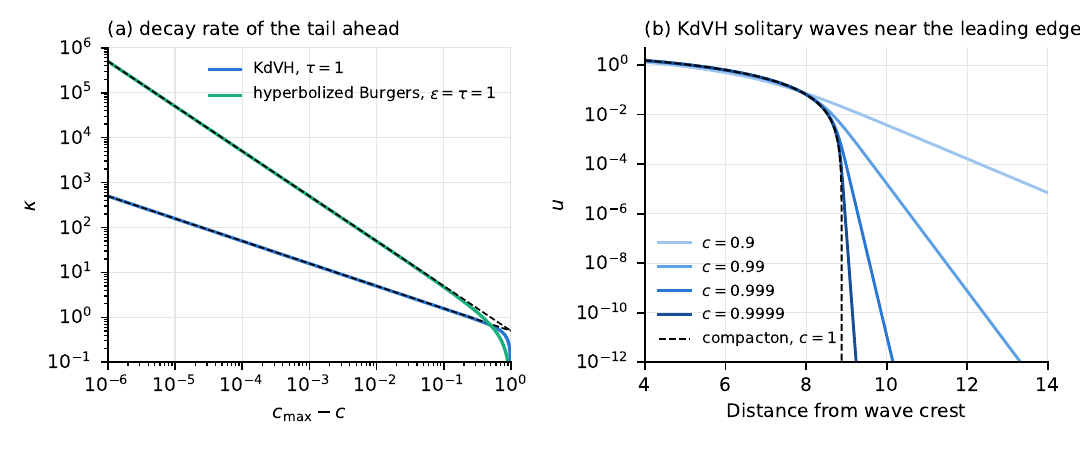}
\caption{\color{revision}(a)~{\color{burgersrevision}Decay rates for
the Burgers front ($\varepsilon=\tau=1$) and the KdVH solitary wave
($\tau=1$), both with $\cmax=1$.}  The dashed lines show $1/[2(1-c)]$ for Burgers
and $1/[2\sqrt{1-c}]$ for KdVH.
(b)~Leading edges of KdVH solitary waves with $\tau=1$ and of the
compacton \eqref{eq:compacton} (dashed).}
\label{fig:tails}
\end{figure}

Figure~\ref{fig:tails}(b) shows how the exponential tail of the KdVH
wave gives way to a compact edge.  Recall from \eqref{eq:kdvh-tw} that
$v=(1-c^2\tau+c\tau u)u'$.  At the speed limit only the term proportional
to $u$ remains in the coefficient of $u'$.  Just below the limit, this
term still dominates until $u$ falls to the level at which the two terms
are equal,
\[
  u=\frac{1-c^2\tau}{c\tau}\sim 2(\cmax-c).
\]
Well below this level the constant term dominates and the profile
decays exponentially.  Thus both the amplitude at which the exponential
tail begins and its decay length tend to zero.
For Burgers, where the same threshold
$u\sim 2(c_{\max}-c)$ follows from~\eqref{eq:ode}, they do so at the same
rate; for KdVH the decay length tends to zero more slowly. The consequences
for the shape of the leading edge are discussed in Section~\ref{sec:tails-edge}.

\subsection{Why the decay rate diverges}\label{sec:tails-rates}

The same Rayleigh quotient that gave the speed bound in
Section~\ref{sec:convex} explains why the decay rate diverges.
Assume the hypotheses of Corollary~\ref{cor:main} and write
$M=e_{qq}(0)$ and $B=S_q(0)$.  Suppose the largest eigenvalue
$\cmax$ of $A_0$ is simple and the linearized source acts on its
eigenvector $r_1$, i.e., $Br_1\ne0$.

Substituting $q=e^{-\kappa(x-ct)}w$ into the linearized equations
$q_t+A_0q_x=Bq$ gives
\begin{equation}\label{eq:tl-rel}
  \kappa(cI-A_0)w=Bw,\qquad
  \det\big(\kappa(cI-A_0)-B\big)=0 .
\end{equation}
For $c$ sufficiently close to $\cmax$ from below, exactly one root has
positive real part, and this root is real, as shown in Appendix~\ref{app:tail-rates}.
This corresponds to the decaying mode at the front of the traveling wave.

Consider the decaying mode and normalize its real amplitude vector $w$
so that $w^TMw=1$.  Since entropy production is nonpositive,
$w^TMBw=\lim_{t\to0}\pi(tw)/t^2\le0$.  Multiplying the first equation
in \eqref{eq:tl-rel} by $w^TM$ gives
\[
  \kappa\big(c-w^TMA_0w\big)=w^TMBw\le0,
\]
from which it follows that
\[
	c\leq w^T M A_0w\leq \cmax.
\]
Since $\kappa>0$, the Rayleigh quotient $w^TMA_0w$ is at least $c$.
By \eqref{eq:rayleigh} it is at most $\cmax$, a value attained by the
normalized eigenvector $r_1$.  As $c\uparrow\cmax$, the lower bound
therefore approaches the upper bound, forcing the quotient to approach
its maximum. Subtracting the inequalities above from $\cmax$, one obtains
\begin{equation}\label{eq:tl-gap}
  0\le \cmax-w^TMA_0w\le \cmax-c\longrightarrow0 .
\end{equation}

To see what this implies for the mode, write $w=\sum_j a_jr_j$ in an
$M$-orthonormal eigenbasis of $A_0$, with eigenvalues
$\cmax=\lambda_1>\lambda_2\ge\cdots\ge\lambda_m$.  The quotient is a
weighted average of the characteristic speeds,
\[
  w^TMA_0w=\sum_j\lambda_j a_j^2,\qquad \sum_j a_j^2=1 .
\]
Each slower family contributes $(\cmax-\lambda_j)a_j^2\ge0$ to
the gap in \eqref{eq:tl-gap}.  Since the gap tends to zero and
$\lambda_j<\cmax$ for $j\ge2$, each of these weights must tend to
zero.  Thus $a_1^2\to1$, and choosing the sign of $w$ so that $a_1>0$
gives $w\to r_1$.  In \eqref{eq:tl-rel}, $(cI-A_0)w$ therefore tends
to zero while $Bw$ tends to $Br_1\ne0$.  It follows that
$\kappa\to\infty$.

Why do the two powers in Section~\ref{sec:tails-examples} arise?
Along a fastest characteristic $x=x_0+\cmax t$, the exponential tail
decays at the temporal rate $\kappa(\cmax-c)$.
There are two cases.  In the case of \emph{direct damping}, as in the
Burgers system, the source damps the fastest family even when this
family is alone.  Then this rate tends to a positive constant, so
$\kappa$ grows like $(\cmax-c)^{-1}$.  In the case of
\emph{conservative coupling}, as in KdVH, the source does not damp the
fastest family when it is alone: it only moves entropy back and forth
between the fastest family and the slower ones, without implying dissipation.
Then the amplitudes of the slower families relative to the fastest one
are of order $1/\kappa$.
The rate at which the fastest family loses amplitude is
then proportional to $1/\kappa$ to leading order.  Balancing this
against $\kappa(\cmax-c)$ gives $\kappa$ proportional to
$(\cmax-c)^{-1/2}$.  Appendix~\ref{app:tail-rates} derives both laws
and their coefficients.
\par\endgroup

\subsection{The leading edge at the speed limit}\label{sec:tails-edge}

{\color{revision}Why does the Burgers front develop a corner at
$\cmax$ while the KdVH compacton is $C^1$?  Let $\delta=\cmax-c$.
In both examples the exponential tail sets in at an amplitude of order
$\delta$.  We saw this for KdVH in Section~\ref{sec:tails-examples}.
{\color{burgersrevision}For Burgers, \eqref{eq:ode} gives
$D(u)=\varepsilon-\tau c^2+\tau c u$.  The constant and linear terms
are equal at $u=(\varepsilon-\tau c^2)/(\tau c)\sim 2\delta$, just as
for KdVH.}
Over one decay
length $1/\kappa$ the amplitude drops by a fixed fraction, so the
magnitude of the slope there is of order $\delta\kappa$.
By \eqref{eq:tl-burgers} and \eqref{eq:tl-kdvh}, this is of order one
for Burgers but only of order $\sqrt{\delta}$ for KdVH.  For KdVH it
is the second derivative, of size $\delta\kappa^2$, that remains of
order one.  This suggests linear contact for Burgers and quadratic
contact for KdVH.}

{\color{revision}A vanishing decay length alone does not imply that a nonlinear wave
reaches the ambient state at a finite point.  Suppose that it does, at
$\xi_0$, and that the fastest family dominates near this edge.  We give
a formal argument for the order of contact.}

Write $\hat q=\sum_j\alpha_j r_j$ in the eigenbasis of
Section~\ref{sec:tails-rates} and let $\Gamma_{jk}=r_j^TMBr_k$.
To leading order, $\Gamma_{11}\alpha_1^2$ is the entropy production of the
state $\alpha_1 r_1$, which contains only the fastest family.  Hence
direct damping means $\Gamma_{11}<0$, and conservative coupling means
$\Gamma_{11}=0$.
Assume smooth coefficients near the ambient state and genuine
nonlinearity of the fastest family there, with
$\nu=\nabla\lambda_1(0)\cdot r_1\ne0$.  In the approximation
$\hat q\approx r_1\alpha_1$, the speed relative to the edge is
$\lambda_1(\hat q)-\cmax\approx\nu\alpha_1$.  Thus the leading transport
term in the first characteristic equation is $\nu\alpha_1\alpha_1'$.

For direct damping {\color{revision}($\Gamma_{11}<0$)} we balance this term against
$\Gamma_{11}\alpha_1$.  For conservative coupling {\color{revision}($\Gamma_{11}=0$)}
the slower families supply the leading source term.  Balancing
$(\lambda_j-\cmax)\alpha_j'$ against $\Gamma_{j1}\alpha_1$ for
$j\ge2$ and integrating up to the edge gives
\begin{equation}\label{eq:tl-slow}
  \alpha_j(\xi)\approx\frac{\Gamma_{j1}}{\cmax-\lambda_j}
                 \int_\xi^{\xi_0}\alpha_1(y)\,dy .
\end{equation}
{\color{revision}Since $\Gamma_{1j}=-\Gamma_{j1}$ in this case
(Appendix~\ref{app:tail-rates}), the two leading balances are}
\begin{equation}\label{eq:tl-edge-ode}
  \nu\alpha_1\alpha_1'\approx
  \begin{cases}
    \Gamma_{11}\alpha_1 & \text{for direct damping},\\[2pt]
    -\gamma\displaystyle\int_\xi^{\xi_0}\alpha_1(y)\,dy
       & \text{for conservative coupling},
  \end{cases}
  \qquad
  {\color{revision}\gamma=\sum_{j=2}^m\frac{\Gamma_{1j}^2}{\cmax-\lambda_j}.}
\end{equation}
Substituting $\alpha_1\sim A s^p$, with $s=\xi_0-\xi$, and matching
powers and coefficients predicts
\begin{equation}\label{eq:tl-edge}
  \alpha_1\sim-\frac{\Gamma_{11}}{\nu}\,s
       \quad\text{for direct damping},\qquad
  \alpha_1\sim\frac{\gamma}{6\nu}\,s^2
       \quad\text{for conservative coupling}.
\end{equation}
In both cases $\nu\alpha_1>0$, so the fastest characteristics just
behind the edge move faster than the wave.

{\color{revision}We can check both predictions using the limits in
\eqref{eq:tl-burgers} and \eqref{eq:tl-kdvh}.
{\color{burgersrevision}In both systems $\lambda_+'(0)=1/2$, so
$\nu\alpha_1\sim u/2$.  For Burgers, \eqref{eq:tl-burgers} and
\eqref{eq:tl-law1} give $-\Gamma_{11}=1/(2\tau)$.  Thus $u\sim s/\tau$,
in agreement with the slope at the corner in \eqref{eq:corner}.}
For KdVH, \eqref{eq:tl-law2} gives $\gamma=1/[2\tau(1+\sqrt\tau)]$.  Thus
$u\sim\gamma s^2/3$, in agreement with Proposition~\ref{prop:tl-kdvh}.}

\section{Other dispersive-hyperbolic systems}\label{sec:more-examples}

The solitary waves of KdVH exist for every speed $0<c<\cmax$.
Figure~\ref{fig:kdvh} suggests that as $c\uparrow\cmax$ they converge to
the compacton \eqref{eq:compacton}, which travels at the speed limit.
We ask whether the same picture holds for five other hyperbolic
approximations of dispersive equations.  Each has an
energy whose Hessian at the ambient state is positive definite and whose
production vanishes identically, so Corollary~\ref{cor:main} applies: no
continuous localized traveling wave is faster than $\cmax$.  The systems
differ in whether the bound is attained.  In four of them, the solitary waves
exist all the way up to $\cmax$, and the wave at $\cmax$ has compact support
(Section~\ref{sec:more-compact}).  In the fifth, the system of Bassi et al.,
the traveling waves that we find are generically generalized solitary waves,
which carry periodic ripples; localized solitary waves appear only at
isolated speeds, and the fastest smooth symmetric traveling wave that we find
moves below $\cmax$ and is not compact (Section~\ref{sec:more-tails}).

Each system contains a relaxation parameter, which we write as $\tau$ and
scale so that the dispersive equation is recovered formally as $\tau\to0$.
For the water-wave systems, $g$ is the gravitational acceleration, $h_0$ is
the still-water depth, and the ambient state is the lake at rest;
all computations use $g=h_0=1$.

\subsection{Solitary waves up to the speed limit}\label{sec:more-compact}

In each system of this subsection, as for KdVH
(Section~\ref{sec:kdvh-compacton}), the traveling-wave equations can be
integrated to a single first-order equation $(\phi')^2=P(\phi)$, where $\phi$
is $u$ or $h-h_0$.  For $c<\cmax$, $P$ has a double zero at $\phi=0$, so the
profile approaches the ambient state exponentially, at the rate $\kappa$ of
Section~\ref{sec:tails}.  At $c=\cmax$ the integral
$\int_0^\delta P(\phi)^{-1/2}\,d\phi$ is finite for small $\delta>0$,
so the profile reaches the ambient state at a finite point.

\paragraph{BBMH.}
Gavrilyuk and Shyue \cite{gavrilyuk2022hyperbolic} approximate the BBM
equation $u_t+uu_x-u_{xxt}=0$ by the system
\begin{equation}\label{eq:bbmh}
  u_t+uu_x+v_x=0,\qquad \tau v_t+u_x=w,\qquad w_t+\tau w_x=-v,
\end{equation}
where $\tau$ is the reciprocal of their relaxation parameter.
The energy $e=\frac12(u^2+\tau v^2+w^2)$, with flux
$F=\frac13u^3+uv+\frac12\tau w^2$, satisfies $e_t+F_x=0$ for smooth
solutions, and its Hessian at $u=v=w=0$ is $\mathrm{diag}(1,\tau,1)$.  The
characteristic speeds at rest are $\tau$ and $\pm\tau^{-1/2}$.  For a
traveling wave that vanishes ahead, the first equation gives
$v=cu-\frac12u^2$, and the other two reduce to
\[
  \big[(1-c^2\tau+c\tau u)\,u'\big]'=\frac{cu-\frac12u^2}{c-\tau} .
\]
Eliminating $v$ and $w$ from the KdVH equations \eqref{eq:kdvh-tw}
gives the same equation with $1+c\tau$ in place of $c-\tau$.
Consequently, if $u_K(\xi)$ is a KdVH solitary wave of speed $c>\tau$,
then $u_K(\ell\xi)$ with $\ell^2=(1+c\tau)/(c-\tau)$ is the BBMH profile
of the same speed and amplitude.  Solitary waves of
elevation exist for $\tau<c<\tau^{-1/2}$, an interval that is nonempty only
when $\tau<1$, and then $\cmax=\tau^{-1/2}$.  At $c=\cmax$ the wave is the
compacton
\[
  u=\frac{8c}{3}\cos^2(k\xi)\quad\text{for }|k\xi|\le\frac\pi2,\qquad
  u=0\ \text{otherwise},\qquad k^2=\frac{1}{16\,(1-\tau^{3/2})} .
\]

\begin{figure}
\centering
\includegraphics[width=\textwidth]{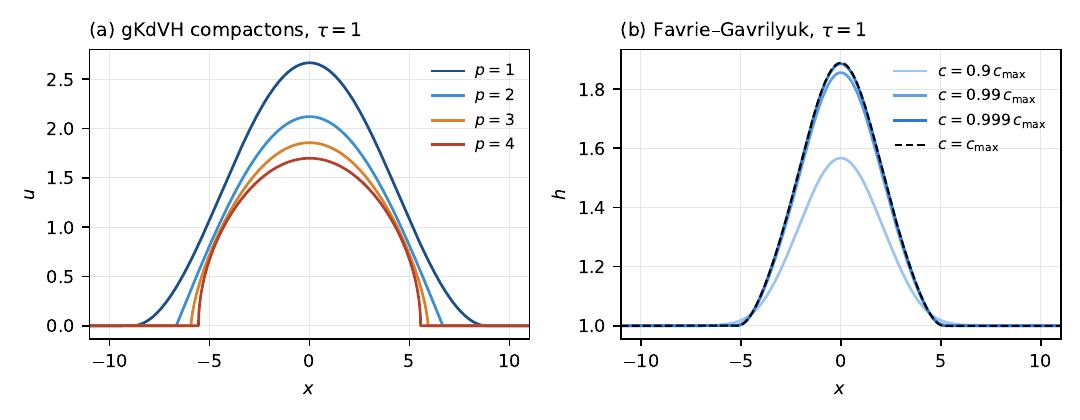}
\caption{Fastest solitary waves of two dispersive-hyperbolic systems, at
$t=0$.  (a)~Compactons \eqref{eq:gkdvh-compacton} of gKdVH with $\tau=1$, at
$c=\cmax=1$, for $p=1,\dots,4$.  The profile meets zero with zero slope for $p=1$, with a
corner for $p=2$, and with infinite slope for $p=3$ and $4$.
(b)~Solitary waves of the Favrie--Gavrilyuk system \eqref{eq:fg} with
$\tau=1$ and $g=h_0=1$, so that $\cmax=\sqrt2$.}
\label{fig:more-compactons}
\end{figure}

\paragraph{Generalized KdVH.}
Replacing $uu_x$ in \eqref{eq:kdvh} by $u^pu_x$, with an integer $p\ge1$,
gives a hyperbolic approximation of the generalized KdV equation
$u_t+u^pu_x+u_{xxx}=0$, which we call gKdVH:
\begin{equation}\label{eq:gkdvh}
  u_t+u^pu_x+w_x=0,\qquad \tau v_t-v_x=-w,\qquad \tau w_t+u_x=v .
\end{equation}
The energy $e$ of \eqref{eq:kdvh-energy} is unchanged, and its flux becomes
$F=u^{p+2}/(p+2)+uw-\frac12v^2$.  The argument used for KdVH in Section~\ref{sec:kdvh} gives
$F\le\big(\tau^{-1/2}+2|u|^p/(p+2)\big)e$, so \ref{A4} holds with
$c_*=\cmax=\tau^{-1/2}$.  For a traveling wave that vanishes ahead,
$w=cu-u^{p+1}/(p+1)$, $v=(1-c^2\tau+c\tau u^p)\,u'$, and
\[
  \big[(1-c^2\tau+c\tau u^p)\,u'\big]'=\frac{cu-u^{p+1}/(p+1)}{1+c\tau} .
\]
Solitary waves of elevation exist for $0<c<\tau^{-1/2}$.  At $c=\cmax$ the
coefficient $1-c^2\tau$ vanishes, and the wave is the compacton
\begin{equation}\label{eq:gkdvh-compacton}
  u=\Big(\frac{2(p+1)^2c}{p+2}\Big)^{1/p}\cos^{2/p}(k\xi)\quad
  \text{for }|k\xi|\le\frac\pi2,\qquad
  u=0\ \text{otherwise},
\end{equation}
with $k=p/\big(2(p+1)\sqrt{\sqrt\tau\,(1+\sqrt\tau)}\big)$,
$v=\sqrt\tau\,u^pu'$ and $w=cu-u^{p+1}/(p+1)$.  For $p=1$ this is
\eqref{eq:compacton}.  Near an edge of the support, $u$ is proportional to
$s^{2/p}$, where $s$ is the distance to the edge, so the regularity of the
compacton decreases as $p$ increases (Figure~\ref{fig:more-compactons}(a)).
For $p=1$, $u$ is continuously differentiable and $u''$ jumps at the edges;
for $p=2$, $u$ has a corner; and for $p\ge3$, $u'$ is unbounded at the edges.
In every case $u$, $v$ and $w$ are continuous, each equation of
\eqref{eq:gkdvh} is a conservation law with a continuous flux, and the
compacton is a weak solution.  It is also an entropy solution: $F-ce$ is
continuous, constant inside the support (where the solution is smooth), and
zero outside, so it vanishes everywhere and $e_t+F_x=0$ in the sense of
distributions.  So the speed limit is attained for every $p$, even though for
$p\ge3$ the compacton is not Lipschitz continuous.

For $p>1$ the quadratic edge prediction in Section~\ref{sec:tails-edge}
does not apply, since $\lambda_1(q)=\cmax+u^p/2+O(u^{2p})$ and hence
$\nu=0$.  The same balance can be read directly from the equation for
$u$ at $c=\cmax$.  Near the edge,
\[
  (u^p u')'\approx\frac{u}{\tau(1+\sqrt\tau)} .
\]
Substitution of $u\sim A s^a$ gives $(p+1)a-2=a$, recovering the
exponent $2/p$ in \eqref{eq:gkdvh-compacton}.

\paragraph{Favrie--Gavrilyuk.}
Favrie and Gavrilyuk \cite{favrie2017rapid} approximate the SGN equations by
a system that, for a flat bottom and with their relaxation parameter
$\lambda$ written as $3/\tau$, reads
\begin{equation}\label{eq:fg}
\begin{aligned}
  & h_t+(hu)_x=0, && (hu)_t+\Big(hu^2+\tfrac12gh^2-\frac{\eta(\eta-h)}{\tau h}\Big)_x=0,\\
  & (h\eta)_t+(hu\eta)_x=hw, && (hw)_t+(huw)_x=-\frac{3(\eta-h)}{\tau h} .
\end{aligned}
\end{equation}
The relative
energy
\[
  e=\tfrac12hu^2+\tfrac12g(h-h_0)^2+\tfrac16hw^2+\frac{(\eta-h)^2}{2\tau h},\qquad
  F=u\Big(e+\tfrac12g(h^2-h_0^2)-\frac{\eta(\eta-h)}{\tau h}\Big),
\]
satisfies $e_t+F_x=0$ for smooth solutions, and its Hessian at the lake at
rest is positive definite.  The characteristic speeds at rest are $0$ (twice)
and $\pm\sqrt{gh_0+1/\tau}$, so $\cmax=\sqrt{gh_0+1/\tau}$.  The
traveling-wave equations reduce to a quadrature, and solitary waves of
elevation exist for $\sqrt{gh_0}<c\le\cmax$.  At $c=\cmax$, $(h')^2$ vanishes
linearly in $h-h_0$, so the wave is a compacton; its amplitude is $8/(9g\tau)$,
but we did not find a closed form for its profile.
Figure~\ref{fig:more-compactons}(b) shows solitary waves converging to it as
$c\uparrow\cmax$, in the same way as those of KdVH in Figure~\ref{fig:kdvh}.

\paragraph{Escalante--Dumbser--Castro.}
The system of Escalante, Dumbser and Castro \cite{escalante2019efficient},
with fields $h$, $u$, a vertical velocity and a non-hydrostatic pressure,
behaves in the same way.  If the square of its artificial sound speed is
written as $1/\tau$, then $\cmax=\sqrt{gh_0+1/\tau}$, the system has an
energy with the properties required by Corollary~\ref{cor:main} (after the
change of variables used for \eqref{eq:bassi} below, which puts its pressure
equation in conservation form), its
traveling-wave equations reduce to a quadrature, and the solitary wave at
$c=\cmax$ is a compacton.

\colorlet{bassirevision}{black}
\subsection{\texorpdfstring{\textcolor{bassirevision}{Traveling waves in the system of Bassi et al.}}{Traveling waves in the system of Bassi et al.}}\label{sec:more-tails}

Bassi et al.\ \cite{bassi2020hyperbolic} propose a different hyperbolic
approximation of the SGN equations.  For a flat bottom, and with the square
of their artificial sound speed written as $1/\tau$, it reads
\begin{equation}\label{eq:bassi}
\begin{aligned}
  & h_t+(hu)_x=0, && (hu)_t+\big(hu^2+\tfrac12gh^2+h\bar p\big)_x=0,\\
  & (hw)_t+(huw)_x=p_b, && (h\sigma)_t+(hu\sigma)_x=12\bar p-6p_b,\\
  & \tau\big[(h\bar p)_t+(hu\bar p)_x\big]+hu_x=-\sigma, \qquad
  && \tau\big[(hp_b)_t+(hup_b)_x\big]=-6\big(w-\tfrac12\sigma\big).
\end{aligned}
\end{equation}
Here $\bar p$ and $p_b$ are the depth-averaged and bottom non-hydrostatic
pressures and $w$ is the depth-averaged vertical velocity.
{\color{bassirevision}In the limit $\tau\to0$, the fifth equation
gives $\sigma=-hu_x$.}
{\color{revision}With $P=\bar p-\tau^{-1}\log(h/h_0)$, the fifth equation
becomes $\tau[(hP)_t+(huP)_x]=-\sigma$, putting \eqref{eq:bassi} in the
form \eqref{eq:system}.  The relative energy and flux
(cf.\ \cite[eq.~(15)]{bassi2020hyperbolic}) are}
\[
  e=\tfrac12h\big(u^2+w^2\big)+\tfrac1{24}h\sigma^2+\tfrac12g(h-h_0)^2
    +\tau h\big(\tfrac12\bar p^2+\tfrac1{12}p_b^2\big),\qquad
  F=u\big(e+\tfrac12g(h^2-h_0^2)+h\bar p\big).
\]
\begingroup\color{revision}
For smooth solutions $e_t+F_x=0$, and the Hessian of $e$ is positive
definite at rest.  Corollary~\ref{cor:main} therefore bounds the speed
of localized waves by the largest characteristic speed at rest,
$\cmax=\sqrt{gh_0+1/\tau}$.
\color{bassirevision}Thus \eqref{eq:bassi} and the Favrie--Gavrilyuk system
\eqref{eq:fg} have the same SGN limit and the same speed bound.

\subsubsection{Traveling wave solutions}
We have not found a reduction to quadrature for \eqref{eq:bassi}.
We therefore seek numerical traveling wave solutions on a domain
$[-L/2,L/2]$ with periodic boundary conditions.  We eliminate $u$ and $\bar p$ by integrating the first two
traveling-wave equations with the constants fixed by the lake at rest.
We solve the remaining four equations by Fourier collocation and
Newton's method, taking $h,p_b$ even and $\sigma,w$ odd about $\xi=0$.

In Figure~\ref{fig:bassi}(a) small ripples about $h_0$ extend from
the central pulse to the ends of the interval.  A pulse with persistent
periodic ripples on both sides is called a \emph{generalized solitary
wave}.  It does not approach the ambient state as $\xi\to+\infty$, so
Theorem~\ref{thm:main} does not bound its speed.

\begin{figure}[!htbp]
\centering
\begin{minipage}[t]{.49\linewidth}
\centering\small\color{revision}
(a) $c=0.93\,\cmax$\par
\includegraphics[width=\linewidth,trim=2bp 184bp 267.4bp 18.8bp,clip]{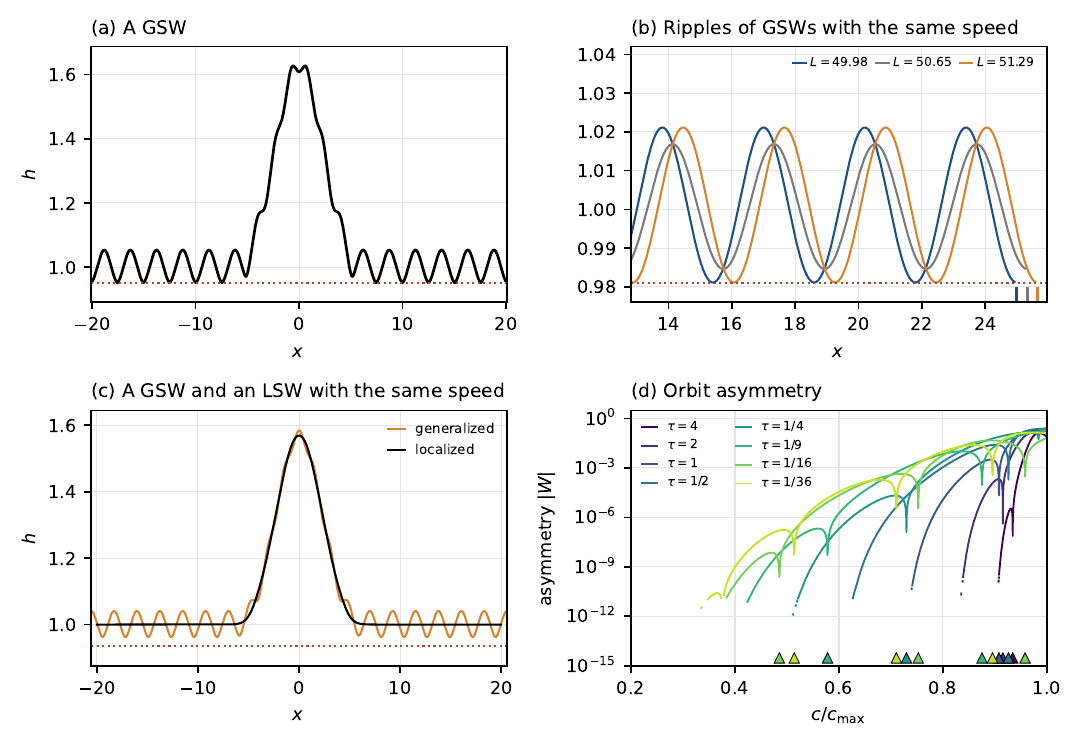}
\end{minipage}\hfill
\begin{minipage}[t]{.49\linewidth}
\centering\small\color{revision}
(b) $c=0.9077\,\cmax$\par
\includegraphics[width=\linewidth,trim=2bp 9.35bp 267.4bp 193.45bp,clip]{Figures/sec5_bassi.pdf}
\end{minipage}
\caption{\color{bassirevision}Profiles of \eqref{eq:bassi} with $g=h_0=\tau=1$.
(a)~A pulse with ripples ($L=40.16$).
(b)~Two waves at the same speed, with ripples (orange, $L=41.12$)
and without visible ripples (black, $L=40$).  The dotted line marks
the depth at which the fastest characteristic speed equals $c$.}
\label{fig:bassi}
\end{figure}

Symmetry and periodicity require $h'=0$ at $\xi=\pm L/2$, so the
interval must end at a crest or a trough of the ripples.  Varying $L$
at fixed $c$ changes how the ripples line up with the central pulse
and can change their amplitude.  Figure~\ref{fig:bassi}(b) shows two
profiles at \emph{the same speed}.  Their central pulses nearly
coincide, yet one has conspicuous ripples while the other appears
to return to rest.

The ripples in Figure~\ref{fig:bassi} travel at the same speed as the
central pulse.  Since they are small, we ask whether the equations
linearized about the lake at rest admit a periodic wave of speed $c$.
{\color{revision}Set $d=\tau(c^2-gh_0)$ and $z=\tau c^2h_0^2\kappa^2$.  For
\eqref{eq:bassi} and $\kappa\ne0$, the characteristic equation
\eqref{eq:tl-rel} reduces to
\[
  (1-d)z^2+12(2-3d)z-72d=0 .
\]
For $\sqrt{gh_0}<c<\cmax$ we have $0<d<1$, so the two roots in $z$
have opposite signs.  The positive root gives a real pair of spatial
eigenvalues, as in Section~\ref{sec:more-compact}.}
The negative root gives $\kappa=\pm i\Omega$, so the linearized
equations also admit a sinusoidal wave of speed $c$ and wavelength
$2\pi/\Omega$.  For example, in a computation with $\tau=1$ and
$c=0.975\,\cmax$, the predicted wavelength is $3.25$ and the measured
distance between successive ripple crests is $3.24$.

{\color{revision}As $c\uparrow\cmax$, $d\uparrow1$ and the quadratic reduces to
$-12z-72=0$.  The negative root tends to $-6$ and the positive root
diverges, since their product is $-72d/(1-d)$.  Thus the ripple
wavelength remains finite and nonzero even as the exponential decay
length tends to zero.}

The linearized equations predict the ripple wavelength but leave the
amplitude undetermined.  How can we tell whether the nearly flat tails
in Figure~\ref{fig:bassi}(b) correspond to a localized wave on the
whole line?  In the periodic computation we imposed symmetry.
We now impose decay as $\xi\to-\infty$ and test for symmetry.

As in the periodic computation, integrating the first two traveling-wave
equations gives
\[
  u=c\left(1-\frac{h_0}{h}\right),\qquad
  h\bar p=ch_0u+\tfrac12 g(h_0^2-h^2).
\]
Substituting into the fifth equation gives
\begin{equation}\label{eq:bassi-depth}
  \tau(c-u)\big[gh+\bar p+1/\tau-(c-u)^2\big]h'=-\sigma .
\end{equation}
Of the four modes above, only $e^{\kappa\xi}$ with $\kappa>0$ tends
to zero as $\xi\to-\infty$.
Choosing the sign for which $h$ increases therefore fixes how the
profile leaves the rest state, up to translation.  For each $c$ we
integrate from near rest along this mode to the first maximum of $h$,
where \eqref{eq:bassi-depth} implies $\sigma=0$.

The traveling-wave equations are unchanged if we reverse $\xi$ and
change the signs of $\sigma$ and $w$.  Thus if $w$ also vanishes at
the maximum, we can reflect the profile there to obtain a solitary
wave returning to rest.  This leaves one scalar condition on $c$, so
we expect such symmetric waves only at isolated speeds
\cite{lombardi2000oscillatory,champneys2001embedded}.
For $\tau=1$ this shooting procedure gives $c\approx0.9077\,\cmax$,
the speed in Figure~\ref{fig:bassi}(b).

\subsubsection{Approaching the speed limit}
Returning to the periodic computations, we fix $c$ and vary $L$.
Near the highest speeds we find smooth symmetric profiles only for
certain intervals of $L$.  Similar intervals recur as we add successive
ripple wavelengths to the domain.  With $\tau=1$, the width of one
such interval decreases from $1.31$ at
$c=0.972\,\cmax$ to $0.48$ at $c=0.975\,\cmax$.

As $L$ approaches either endpoint of this interval, the depth at the
ripple troughs approaches the \emph{sonic depth}, at which the fastest
local characteristic speed $u+\sqrt{gh+\bar p+1/\tau}$ equals $c$.
There the coefficient of $h'$ in \eqref{eq:bassi-depth} vanishes,
so we can no longer solve that equation for $h'$.
Figure~\ref{fig:bassi}(a) shows a nearly sonic trough at a lower speed.
As $c\uparrow\cmax$, the sonic depth rises to $h_0$, leaving less and
less room for the ripples below $h_0$.

For $\tau=1$ the fastest smooth symmetric wave we found traveled at
$c\approx0.975\,\cmax$ and still had ripples.  Our computations suggest
that this family ends below $\cmax$.  We found no family of localized
waves approaching a compacton as in Figure~\ref{fig:more-compactons}(b).
\par\endgroup

\subsection{Summary}

Table~\ref{tab:more-examples} compares the five systems with KdVH.
In each case Corollary~\ref{cor:main} gives the speed limit $\cmax$.
For KdVH and the systems of Section~\ref{sec:more-compact}, the only
nonzero roots of \eqref{eq:tl-rel} form a real pair.  In each of these
systems the traveling-wave equations reduce to a planar system and the
solitary wave at $\cmax$ is a compacton.  The system of Bassi et al.\ also
has an imaginary pair, which accounts for the periodic ripples.  We find
localized solitary waves only at isolated speeds, and the fastest smooth
symmetric wave we find travels below $\cmax$.

\begin{table}[!htbp]
\centering
\small
\begin{tabular}{@{}lllll@{}}
\hline
system & limit & $\cmax$ & roots & fastest wave found\\
\hline
KdVH \eqref{eq:kdvh} & KdV & $\tau^{-1/2}$ & $\pm\kappa$ & compacton at $\cmax$\\
BBMH \eqref{eq:bbmh}, $\tau<1$ & BBM & $\tau^{-1/2}$ & $\pm\kappa$ & compacton at $\cmax$\\
gKdVH \eqref{eq:gkdvh} & gen.\ KdV & $\tau^{-1/2}$ & $\pm\kappa$ & compacton at $\cmax$\\
Favrie--Gavrilyuk \eqref{eq:fg} & SGN & $\sqrt{gh_0+1/\tau}$ & $\pm\kappa$ & compacton at $\cmax$\\
Escalante et al.\ \cite{escalante2019efficient} & SGN & $\sqrt{gh_0+1/\tau}$ & $\pm\kappa$ & compacton at $\cmax$\\
Bassi et al.\ \eqref{eq:bassi} & SGN & $\sqrt{gh_0+1/\tau}$ & $\pm\kappa$, $\pm i\Omega$ & {\color{revision}gen.\ solitary wave below $\cmax$}\\
\hline
\end{tabular}
\caption{Traveling waves of KdVH and the five hyperbolic approximations
in Section~\ref{sec:more-examples}.  The second column gives the dispersive
equation obtained formally as $\tau\to0$.  The fourth column gives the
nonzero roots of \eqref{eq:tl-rel} for $c_0<c<\cmax$, where $c_0$ is
$0$ for KdVH and gKdVH, $\tau$ for BBMH, and $\sqrt{gh_0}$ for the SGN
approximations.  {\color{revision}For the system of Bassi et al.,
we estimate where the family ends by extrapolating the squared width
of the interval of periods linearly to zero.  This gives
$c/\cmax\approx0.975$ for $g\tau h_0=1$ and $0.956$ for $g\tau h_0=1/9$.}}
\label{tab:more-examples}
\end{table}

\begin{remark}[Rotating shallow water]
A real pair of roots alone does not guarantee the existence of solitary
waves.  For the one-dimensional rotating shallow water equations
\cite{cheng2018singularity} with Coriolis parameter $f>0$, the nonzero
roots of \eqref{eq:tl-rel} are $\pm f/\sqrt{gh_0-c^2}$ for
$0<c<\cmax=\sqrt{gh_0}$.  Suppose a continuous traveling wave of speed
$c>0$ satisfies the energy inequality and tends to rest at both ends.
The mass and transverse momentum
equations give $h(u-c)=-ch_0$ and $h_0v'=f(h-h_0)$, where $u$ and $v$
are the longitudinal and transverse velocities.  Thus $v\in C^1$.
If $v\not\equiv0$,
$|v|$ attains a positive maximum.  There $v'=0$, so $h=h_0$ and $u=0$.
The relative energy flux in the moving frame is then
$F-ce=-ch_0v^2/2<0$, contradicting Step~2 of the proof of
Theorem~\ref{thm:main}.  Thus $v\equiv0$, which forces $h\equiv h_0$
and $u\equiv0$.
\end{remark}

\section{Conclusion}\label{sec:conclusion}

Hyperbolic systems with dispersive source terms can support continuous solitary
traveling waves.  We have shown that these waves are subject to a speed limit:
when the system has a
convex entropy, no continuous wave can travel faster
than the largest characteristic speed of the ambient state.  

One consequence concerns hyperbolic approximations of dispersive
equations.  KdV solitons can have arbitrarily large speed, but any
hyperbolic approximation with a convex energy imposes a finite speed limit
$\cmax(\tau)$ that grows as the relaxation parameter $\tau$ decreases.
Waves of the original equation that are faster than this limit cannot be
reproduced by the approximation; numerical simulations of larger waves typically exhibit shocks.  In
practice this gives a simple criterion for choosing $\tau$: $\cmax(\tau)$
must comfortably exceed the speed of the fastest wave of interest.  It is
worth noting that very fast solitons of KdV are physically unrealistic
as a model of water waves \cite{brun2018convective}, so the speed limit of the
hyperbolic approximation is not necessarily a defect.

\begin{figure}
\centering
\includegraphics[width=\textwidth]{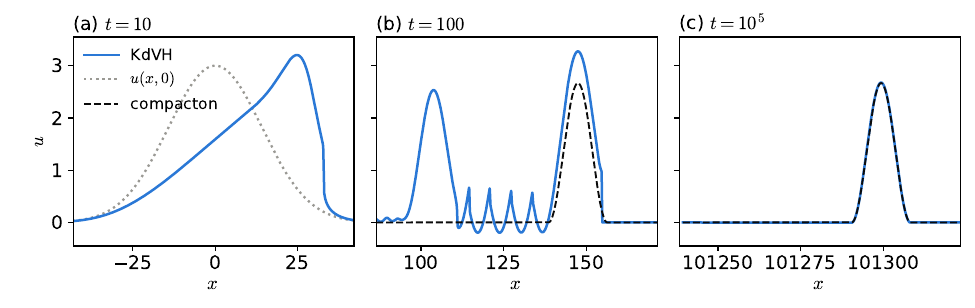}
\caption{Long-time evolution of the larger hump of
Figure~\ref{fig:kdvh-shock}, $u(x,0)=3e^{-(x/20)^2}$, for KdVH with
$\tau=1$ ($\cmax=1$).
(a)~At $t=10$ the front of the hump has steepened into a shock; the
dotted line is $u(x,0)$.
(b)~At $t=100$ the leading wave travels at $c\approx 1.28$ with a shock at
its front, and is followed by a train of peaked waves and a second large
wave.
(c)~At $t=10^5$ the leading wave is nearly indistinguishable from the
compacton \eqref{eq:compacton}: its crest exceeds $8/3$ by less than $1\%$.
It still travels slightly faster than $\cmax$ and has a weak shock at its
front, too small to see at this scale.
Dashed: the compacton, placed to fit the leading wave.  Each panel spans 85
units in $x$.}
\label{fig:kdvh-decay}
\end{figure}

What happens eventually to localized waves that move faster than $\cmax$ and hence involve shocks? 
A computational experiment is illustrated
in Figure \ref{fig:kdvh-decay}, which shows a long-time simulation of a large-amplitude initial pulse for the KdVH system.
The leading wave forms a shock at the front edge and a trailing
train of quasi-periodic peaked waves.  Remarkably, it appears to
decay asymptotically to exactly the $\cos^2$ solitary wave of speed $\cmax$.   We conjecture that this behavior is general: large-amplitude waves that initially move faster than $\cmax$ eventually decay to become a traveling wave with speed $\cmax$.  
This is reminiscent of the Stokes wave of maximum amplitude; a thorough study is the subject of ongoing work.

\section*{Acknowledgments}

We are grateful to Prof. Tommaso Ruggeri for insightful discussions
related to this work.  This work was supported by funding from KAUST
and was done while GR was a visiting professor at KAUST.  GR is a
member of the Italian National Group of Scientific Computing (GNCS).

\section*{Use of artificial intelligence}

The authors used Anthropic's Claude Opus 5.5 and OpenAI's
GPT-6.2 Astra and GPT-6.3 Astra to assist in developing and
refining mathematical arguments, exploring generalizations of
the results, writing and debugging numerical codes, analyzing
computational results, and drafting and revising portions of
the manuscript. The authors take full responsibility for the
content of the paper.

\bibliographystyle{abbrv}
\bibliography{references}

\appendix

\input{Appendix_Burgers}

\begingroup\color{revision}
\section{Decay rates near the speed limit}\label{app:tail-rates}
\setcounter{equation}{0}
\renewcommand{\theequation}{\thesection.\arabic{equation}}

Under the hypotheses of Section~\ref{sec:tails-rates}, we show that for
$c$ sufficiently close to $\cmax$ from below, \eqref{eq:tl-rel} has a
unique root with positive real part.  We then derive the two asymptotic
laws for this root.

\paragraph{Existence.}
Prescribe a small decay length $h=1/\kappa>0$.  By \eqref{eq:tl-rel},
$c$ must be an eigenvalue of $A_0+hB$.  Since $\cmax$ is a simple
real eigenvalue at $h=0$, the implicit function theorem applied to the
characteristic polynomial gives a real eigenvalue $c(h)$ with
$c(0)=\cmax$.  The Rayleigh quotient bound \eqref{eq:tl-gap} gives
$c(h)\le\cmax$.  Equality would force the eigenvector to be parallel
to $r_1$ and hence $Br_1=0$, contrary to hypothesis.  Thus
$c(h)<\cmax$ for small $h>0$.  By continuity this branch covers every
speed sufficiently close to $\cmax$ from below.

\paragraph{Uniqueness.}
For $\lambda_2<c<\cmax$, every real solution of the linearized
traveling-wave equations $(A_0-cI)q'=Bq$ satisfies
\[
  \big(q^TM(A_0-cI)q\big)'=2q^TMBq\le0 .
\]
If $q$ decays ahead, the quadratic form tends to zero and so is
nonnegative everywhere.  On nonzero vectors $M$-orthogonal to $r_1$,
however, it is strictly negative.  Thus a decaying solution with
$r_1^TMq(0)=0$ has $q(0)=0$ and vanishes identically by uniqueness
for the linear ODE.  A single scalar $r_1^TMq(0)$ therefore determines
a decaying solution, so the space of such solutions has dimension at
most one.  This rules out two distinct positive roots as well as a
nonreal decaying root, whose mode would have independent real and
imaginary parts.

\paragraph{The two rates.}
Write $w=\sum_j a_jr_j$ as in Section~\ref{sec:tails-rates}, now
rescaling $w$ so that $a_1=1$.  We still have $a_j\to0$ for $j\ge2$
as $c\uparrow\cmax$.  Taking components in \eqref{eq:tl-rel} gives
\begin{equation}\label{eq:tl-char}
  \kappa(c-\lambda_j)a_j=\sum_{k=1}^m\Gamma_{jk}a_k,\qquad
  \Gamma_{jk}=r_j^TMBr_k .
\end{equation}
The first equation gives
\begin{equation}\label{eq:tl-law1}
  (\cmax-c)\kappa\ \longrightarrow\ -\Gamma_{11}.
\end{equation}
This determines the leading term when $\Gamma_{11}<0$.

If $\Gamma_{11}=0$, then $\Gamma_{1j}=-\Gamma_{j1}$ for all $j$.
Indeed, $\Gamma+\Gamma^T$ is negative semidefinite by $q^TMBq\le0$,
so a zero diagonal entry forces the corresponding row to vanish.
For $j\ge2$, \eqref{eq:tl-char} gives
\[
   \kappa a_j\ \longrightarrow\ \frac{\Gamma_{j1}}{\cmax-\lambda_j}.
\]
Multiplying the first equation by $\kappa$ now gives
\begin{equation}\label{eq:tl-law2}
  (\cmax-c)\kappa^2=-\sum_{j=2}^m\Gamma_{1j}\kappa a_j
  \ \longrightarrow\ \sum_{j=2}^m\frac{\Gamma_{j1}^2}{\cmax-\lambda_j}
  =\gamma>0 ,
\end{equation}
since $Br_1\ne0$.  In particular, this second law applies when
$\pi\equiv0$, since then $\Gamma$ is skew-symmetric.
\par\endgroup

\end{document}

%% file: hyperbolized_burgers_tw_revised.tex
As a simple model, we consider a hyperbolic approximation of the viscous Burgers equation:
\begin{equation}\label{eq:hb}
  u_t + u u_x - \varepsilon v_x = 0, \qquad \tau v_t - u_x = -v .
\end{equation}
As $\tau \to 0$, the system relaxes to the viscous Burgers equation $u_t + uu_x = \varepsilon u_{xx}$.
It can be written in the form
\[
  U_t + A(U)\,U_x = R
\]
with $U = (u,v)^T$, $R = (0,-v/\tau)^T$, and
\[
  A = \begin{pmatrix} u & -\varepsilon \\ -1/\tau & 0 \end{pmatrix}.
\]
The eigenvalues of the system are the roots of 
the characteristic polynomial 
\begin{equation}
p(\lambda) \equiv \lambda^2 - u\lambda - \varepsilon/\tau
= (\lambda-\lambda_+)(\lambda-\lambda_-),
	\label{eq:p}
\end{equation}
 with
\[
  \lambda_\pm(u) = \frac{u}{2} \pm \sqrt{\left(\frac{u}{2}\right)^2 + \frac{\varepsilon}{\tau}} ,
\]
and $\lambda_-(u) < 0 < \lambda_+(u)$.

{\color{burgersrevision}We take $(u,v)=(0,0)$ as the ambient state.
For $\varepsilon,\tau>0$ the entropy pair
\[
  e=\tfrac12(u^2+\varepsilon\tau v^2),\qquad
  F=\tfrac13 u^3-\varepsilon uv
\]
has entropy production $\pi=-\varepsilon v^2$.  Since the Hessian of
$e$ is positive definite, Corollary~\ref{cor:main} gives the speed
limit $\cmax=\lambda_+(0)=\sqrt{\varepsilon/\tau}$.}

Let us look for a traveling wave solution moving with velocity $c>0$, i.e.\
$u = u(\xi)$, $v = v(\xi)$, $\xi = x - ct$.
Inserting this ansatz into system~\eqref{eq:hb} one obtains
\begin{equation}\label{eq:tw}
  \frac{d}{d\xi}\left(\frac12 u^2 - cu - \varepsilon v\right) = 0, \qquad
  \frac{d}{d\xi}(\tau c\, v + u) = v .
\end{equation}
{\color{burgersrevision}We seek fronts with
\[
  \lim_{\xi\to-\infty}u(\xi)=u_L\ne0,\qquad
  \lim_{\xi\to+\infty}u(\xi)=0 .
\]
Then $v$ tends to zero at both ends (Appendix~\ref{app:scaling}).
Integrating the first equation of \eqref{eq:tw} and using the limit
ahead of the front gives
\begin{equation}\label{eq:first-integral}
  \varepsilon v=P(u):=\tfrac12 u(u-2c).
\end{equation}
At the other end, $P(u_L)=0$ and $u_L\ne0$, so $u_L=2c$.  Thus the
speed $c$ is half the jump in $u$.  Eliminating $v$ from the second
equation of \eqref{eq:tw} gives}
\begin{equation}\label{eq:ode}
  D(u)\, \frac{du}{d\xi} = P(u), \qquad
  D(u) := \varepsilon + \tau c\,(u-c) = -\tau\,p(c) = -\tau
\big(c-\lambda_+(u)\big)\big(c-\lambda_-(u)\big),
\end{equation}
where $p$ is defined in \eqref{eq:p}.
Equation~\eqref{eq:ode} is singular exactly when the wave speed equals a characteristic speed. Since $c>0>\lambda_-$, only the fast family $\lambda_+$ matters.

\subsubsection{Nondimensional form}
{\color{burgersrevision}Let $\ell=2\varepsilon/c$ be the width of the
viscous Burgers shock.  In the variables
\begin{equation}\label{eq:scaling}
  w=\frac{u}{c}-1,\qquad z=\frac{\xi}{\ell},\qquad y=\frac{\ell}{c}\,v ,
\end{equation}}
the end states become $w = \pm 1$, and the traveling wave equations take the form (Appendix~\ref{app:scaling})
\begin{equation}\label{eq:ode-nd}
  (1+\theta w)\,\frac{dw}{dz} = w^2 - 1, \qquad y = w^2 - 1, \qquad
  w(-\infty) = 1,\quad w(+\infty) = -1,
\end{equation}
where
{\color{burgersrevision}
\begin{equation}\label{eq:theta}
  \theta:=\frac{\tau c^2}{\varepsilon}
         =\left(\frac{c}{\cmax}\right)^2 .
\end{equation}}
Thus all the physical parameters enter the profile only through $\theta$.
{\color{burgersrevision}Equivalently, $\theta$ is the ratio of the
relaxation length $\tau c$ to the half-width $\ell/2=\varepsilon/c$
of the viscous Burgers shock.  To see how the relaxation length enters,
consider the relation between $v$ and $u'$.}
In the viscous Burgers equation the flux variable is simply $v = u_x$.
In the relaxation system, instead, the second equation of~\eqref{eq:tw}, written as
$\tau c\, v' - v = -u'$, has the unique bounded solution
\begin{equation}\label{eq:v-average}
  v(\xi) = \int_0^\infty u'(\xi+\eta)\, \frac{e^{-\eta/(\tau c)}}{\tau c}\, d\eta .
\end{equation}
Thus $v$ is a weighted average of the slope
over the region ahead of $\xi$, with an exponential weight of length $\tau c$
(for $\tau\to 0$ the weight concentrates at $\eta=0$ and one recovers $v = u'$).
The traveling wave is close to the viscous one when this averaging window is short
compared with the shock width ($\theta \ll 1$), and it degenerates when the two lengths
become comparable ($\theta \approx 1$).
The ODE~\eqref{eq:ode-nd} is singular at $w^* = -1/\theta$. This point lies inside the range $(-1,1)$ of the profile if and only if $\theta>1$.
{\color{burgersrevision}When $c=\cmax$, the singular point $w^*=-1$
coincides with the state ahead of the front.}

\begin{proposition}\label{prop:tw}
{\color{burgersrevision}Let $c>0$.  A smooth traveling front of
\eqref{eq:hb} with speed $c$ connecting $(2c,0)$ to $(0,0)$ exists if
and only if $c<\cmax$.  At $c=\cmax$ the front is Lipschitz continuous
and has a corner.  For $c>\cmax$ no continuous front exists.}
\end{proposition}

The proof is given in Appendix~\ref{app:proof}.

\subsubsection{Explicit solution}
Equation~\eqref{eq:ode-nd} can be solved in closed form.
Consider first the case $\theta = 0$, i.e.\ the viscous Burgers equation.
Then~\eqref{eq:ode-nd} reduces to
\[
  \frac{dw}{dz} = w^2 - 1, \qquad w(-\infty) = 1,\quad w(+\infty) = -1,
\]
whose solution is the classical viscous profile $w = -\tanh(z-z_0)$.
For $\theta > 0$ we keep the same function $w = -\tanh s$, now with $s$ as a parameter,
and ask at which position $z$ each value of $w$ is attained.
Since $dw/ds = -\operatorname{sech}^2 s = w^2-1$, equation~\eqref{eq:ode-nd} gives
$dz/ds = 1+\theta w = 1-\theta\tanh s$, and integrating yields (see Appendix~\ref{app:param} for details)
\begin{equation}\label{eq:param}
  w(s) = -\tanh s, \qquad
  z(s) = z_0 + s - \theta\ln\cosh s, \qquad
  y(s) = -\operatorname{sech}^2 s, \qquad s\in\mathbb{R},
\end{equation}
where $z_0$ is an arbitrary shift.

\begin{figure}
  \centering
  \includegraphics[width=\textwidth]{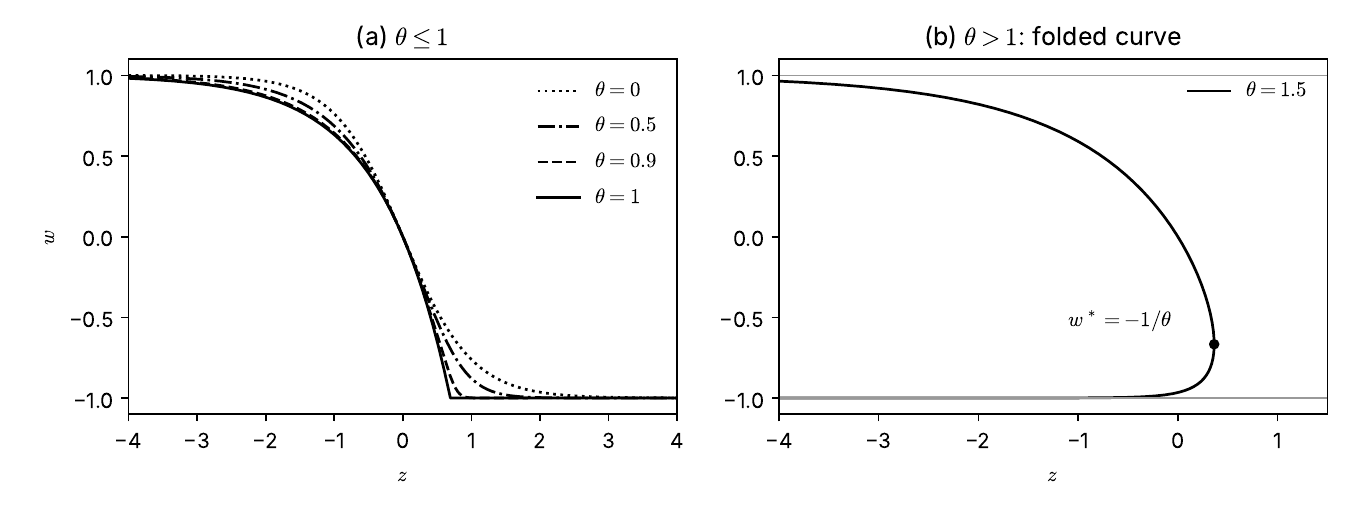}
  \caption{Nondimensional traveling waves~\eqref{eq:param} with $z_0 = 0$.
  {\color{burgersrevision}(a) The front steepens as $c$ approaches
  $\cmax$.  At $\theta=1$ it reaches $w=-1$ at a finite point with a corner.}
  (b) $\theta = 1.5$: the solution curve folds back at $w^* = -1/\theta$, where $dw/dz = \infty$, and {\color{burgersrevision}no continuous front exists.}}
  \label{fig:tw}
\end{figure}

For $\theta = 0$ this gives back $z = z_0 + s$.
In words: the traveling wave has \emph{the same shape as the viscous Burgers shock,
drawn on a distorted space axis}. An interval $ds$ is mapped to an interval
$dz = (1+\theta w)\,ds$. Ahead of the shock ($w<0$) the factor $1+\theta w$ is smaller
than one and the profile is compressed; behind the shock ($w>0$) it is larger than one
and the profile is stretched.
Formula~\eqref{eq:param} describes the graph of a function $w(z)$ only if $z(s)$ is
increasing, i.e.\ if $1+\theta w>0$ for all $w\in(-1,1)$, which holds if and only if $\theta\le 1$.
The profiles are shown in Fig.~\ref{fig:tw}. We now describe how they change with $\theta$.

\emph{Small $\theta$} (viscous limit $\tau\to0$, or weak shocks {\color{burgersrevision}$c\to0^+$}):
the compression ahead and the stretching behind make the profile
lose its odd symmetry; it is steeper ahead of the shock and smoother behind it.
To first order (with $z_0 = 0$),
$w = -\tanh z - \theta\,\operatorname{sech}^2 z\,\ln\cosh z + O(\theta^2)$.

\emph{$\theta$ close to $1$} ($c$ close to {\color{burgersrevision}$\cmax$}):
at the front, where $w\approx -1$, the compression factor $1+\theta w \approx 1-\theta$
tends to zero. Surprisingly, the maximum slope stays bounded:
$\max_z |dw/dz| = 2/\big(1+\sqrt{1-\theta^2}\big)$, which only grows from $1$ to $2$.
{\color{burgersrevision}The change is most apparent in the tail ahead
of the shock.  There $w+1$ decays exponentially at rate $2/(1-\theta)$
in $z$, so $u$ approaches zero more and more abruptly.}  Moreover,
$\max|d^2w/dz^2| = O\big((1-\theta)^{-1}\big)$.

\emph{$\theta = 1$} ({\color{burgersrevision}$c=\cmax$}).
{\color{burgersrevision}As $s\to+\infty$, $z(s)\to z_0+\ln 2$.
The front reaches $u=0$ at a finite point $z_1$ and has the explicit form}
\begin{equation}\label{eq:corner}
  w(z) = 1 - 2e^{\,z - z_1}\ \ (z\le z_1), \qquad w(z) = -1\ \ (z \ge z_1), \qquad z_1 = z_0 + \ln 2 .
\end{equation}
The slope jumps from $-2$ to $0$ at $z_1$.
{\color{burgersrevision}In the original variables $u'$ jumps from
$-2c/\ell=-1/\tau$ to zero.  The corner travels at the characteristic
speed $\lambda_+(0)=\cmax$.}

\emph{$\theta>1$}:
the factor $1+\theta w$ vanishes at $w^* = -1/\theta \in (-1,1)$.
Formula~\eqref{eq:param} still solves~\eqref{eq:ode-nd}, but $z(s)$ turns back at $w^*$:
the curve $(z(s),w(s))$ folds over, with a vertical tangent at $w = w^*$
(Fig.~\ref{fig:tw}(b)). {\color{burgersrevision}For these speeds
there is no continuous traveling front.}

\begingroup\color{burgersrevision}
\begin{remark}[Nonzero right states]\label{rem:nonzero-right-states}
For Burgers' equation, traveling fronts depend only on the difference
$u_R-u_L$, up to a Galilean shift.  The hyperbolized Burgers system
is not Galilean invariant, but traveling waves with a general right
state $u_R$, with $u_L>u_R$, can still be written in the form \eqref{eq:ode-nd}.
Integrating the first equation of \eqref{eq:tw} gives
$c=(u_L+u_R)/2$ and $\varepsilon v=\tfrac12(u-u_L)(u-u_R)$.
If $c>0$, set $a=(u_L-u_R)/2$.  We recover \eqref{eq:ode-nd} with
\[
  w=\frac{u-c}{a},\qquad \ell=\frac{2\varepsilon}{a},\qquad
  z=\frac{\xi}{\ell},\qquad y=\frac{\ell v}{a},\qquad
  \theta=\frac{\tau ca}{\varepsilon}.
\]
Since $D(u_R)=\varepsilon(1-\theta)$, the same classification holds
with $\cmax=\lambda_+(u_R)$.
\end{remark}
\endgroup

%% file: Appendix_Burgers.tex
\appendix
\renewcommand{\thesection}{\Alph{section}}
\setcounter{section}{0}
\setcounter{equation}{0}
\renewcommand{\theequation}{A.\arabic{equation}}

\section{Traveling waves of the hyperbolized Burgers equation}

{\color{burgersrevision}We consider fronts with speed $c>0$ and
$u(\xi)\to0$ as $\xi\to+\infty$.}  Primes denote derivatives with
respect to $\xi$.

\subsection{End states and nondimensional form}\label{app:scaling}

\emph{End states.}
{\color{burgersrevision}By the first equation of \eqref{eq:tw},
$\tfrac12 u^2-cu-\varepsilon v$ is constant.  Since $u$ has limits at
both ends, so does $v$.  Denote these limits by $v_\pm$.}
Integrating the second equation of~\eqref{eq:tw} over $[\xi,\xi+1]$ gives
\[
  \int_\xi^{\xi+1} {\color{burgersrevision}v(\eta)}\,d\eta = \big[u + \tau c\, v\big]_\xi^{\xi+1} \longrightarrow 0 \qquad (\xi\to\pm\infty),
\]
while the left-hand side tends to $v_\pm$. Hence $v_\pm = 0$.
{\color{burgersrevision}The limit at $+\infty$ then gives
\eqref{eq:first-integral}, and the limit at $-\infty$ gives
$u_L(u_L-2c)=0$.  Since $u_L\ne0$, we have $u_L=2c$.}

\emph{Equation for $u$.}
Since $v = P(u)/\varepsilon$, we have $v' = (u-c)\,u'/\varepsilon$. Substituting into $\tau c\,v' + u' = v$ and multiplying by $\varepsilon$ gives~\eqref{eq:ode}.
The factorization of $D$ follows from $D(u) = -\tau\,(c^2 - uc - \varepsilon/\tau)$ and the fact that $\lambda_\pm(u)$ are the roots of $\lambda^2 - u\lambda - \varepsilon/\tau$.

\emph{Nondimensional form.}
{\color{burgersrevision}Substituting $u=c(1+w)$ gives
\[
  P(u)=\frac{c^2}{2}(w^2-1),\qquad
  D(u)=\varepsilon+\tau c^2 w=\varepsilon(1+\theta w).
\]
Since $u'=(c/\ell)\,dw/dz$ and $c\ell=2\varepsilon$,
\eqref{eq:ode} reduces to $(1+\theta w)\,dw/dz=w^2-1$.
Also, $y=\ell P(u)/(c\varepsilon)=w^2-1$.  For continuous profiles
we write the second equation of \eqref{eq:tw} in the form}
\begin{equation}\label{eq:A-cons}
  \frac{d}{dz}\,g(w) = y = w^2 - 1, \qquad g(w) := w + \frac{\theta}{2}\,(w^2-1),
\end{equation}
{\color{burgersrevision}since $u+\tau c\,v=c(1+g(w))$.  In particular,
$g'(w)=1+\theta w$.}

\emph{Length-scale interpretation.}
The solution of $\tau c\,v' + u' = v$ that is bounded as $\xi \to +\infty$ is
$v(\xi) = (\tau c)^{-1}\int_\xi^\infty e^{-(\eta-\xi)/(\tau c)}\,u'(\eta)\,d\eta$.
So $v$ is a weighted average of $u'$ over a window of length $\tau c$ ahead of $\xi$, and $\theta = 2\tau c/\ell$.

\subsection{Proof of Proposition~\ref{prop:tw}}\label{app:proof}

{\color{burgersrevision}By \eqref{eq:theta} it suffices to compare
$\theta$ with $1$.  For any continuous traveling front,
\eqref{eq:A-cons} gives
\[
  g(w(z_2))-g(w(z_1))=\int_{z_1}^{z_2}\big(w(z)^2-1\big)\,dz .
\]
Thus $g(w(z))$ is continuously differentiable even at points where
$w$ may fail to be differentiable.

\emph{Case $\theta<1$.}
In \eqref{eq:param}, $dz/ds=1-\theta\tanh s\ge1-\theta>0$.
Hence $z(s)$ increases from $-\infty$ to $+\infty$ and has a smooth
inverse.  This gives a smooth front from $w=1$ to $w=-1$.

\emph{Case $\theta=1$.}
Wherever $w\ne-1$, $g'(w)\ne0$ and \eqref{eq:A-cons} gives
$dw/dz=w-1$.  The branch through $w=0$ has the form $w=1-2e^{z-z_1}$.
It reaches $w=-1$ at $z_1$ with slope $-2$.  Any departure from $-1$
to the right would take $w$ below $-1$, where it would continue
decreasing and could never approach $-1$ again.  Thus $w=-1$ for
$z\ge z_1$.  This gives \eqref{eq:corner}, which satisfies
\eqref{eq:A-cons} across the corner since $w^2-1$ vanishes there.
The profile is Lipschitz continuous, with a jump in $u'$ from
$-2c/\ell=-1/\tau$ to zero.

\emph{Case $\theta>1$.}
A continuous front from $1$ to $-1$ must take the value
$w^*=-1/\theta\in(-1,0)$ at some $z^*$.  Since $g$ has its minimum
at $w^*$, the derivative of $g(w(z))$ must vanish at $z^*$.
But \eqref{eq:A-cons} gives the strictly negative value
$(w^*)^2-1$, a contradiction. \qed}

\subsection{Parametric solution and its properties}\label{app:param}

\emph{Derivation.}
Since $w$ is monotone between $1$ and $-1$, set $w = -\tanh s$, $s\in\mathbb{R}$. Then $dw/ds = -\operatorname{sech}^2 s$ and $w^2 - 1 = -\operatorname{sech}^2 s$.
Writing~\eqref{eq:ode-nd} as $dz/dw = (1+\theta w)/(w^2-1)$, we get
\[
  \frac{dz}{ds} = \frac{1+\theta w}{w^2-1}\,\frac{dw}{ds} = 1 - \theta\tanh s .
\]
Integrating yields~\eqref{eq:param}; $y = w^2 - 1 = -\operatorname{sech}^2 s$.
Eliminating $s$, using $1\mp\tanh s = e^{\mp s}/\cosh s$, gives the implicit form
\[
  \frac{(1-w)^{1+\theta}}{(1+w)^{1-\theta}} = K\,e^{2(z-z_0)}, \qquad K>0 .
\]
This can be solved explicitly for $w$ when $(1+\theta)/(1-\theta)$ is a small integer; for instance, $\theta = 1/3$ gives a quadratic.

\emph{Monotonicity of $z(s)$.}
$dz/ds = 1-\theta\tanh s$.
\begin{itemize}
\item $\theta<1$: $dz/ds>0$, with $z \sim (1-\theta)s$ as $s\to+\infty$ and $z\sim(1+\theta)s$ as $s\to-\infty$. So $s\mapsto z$ is a smooth bijection of $\mathbb{R}$, and~\eqref{eq:param} defines a smooth monotone profile.
\item $\theta = 1$: $z = z_0 + s - \ln\cosh s \to z_0 + \ln 2$ as $s\to+\infty$, which recovers~\eqref{eq:corner}.
\item $\theta>1$: $z(s)$ has a maximum at $\tanh s = 1/\theta$, i.e.\ at $w = w^*$, and $z \to -\infty$ as $s\to\pm\infty$: the curve is folded.
\end{itemize}

\emph{Tails.}
{\color{burgersrevision}For $\theta<1$, linearizing \eqref{eq:ode-nd}
at $w=1$ and $w=-1$ gives the respective decay rates $2/(1+\theta)$
behind the front and $2/(1-\theta)$ ahead of it in the coordinate $z$.
In the original coordinate $\xi$, the forward decay rate is
\[
  \kappa=\frac{2}{\ell(1-\theta)}
        =\frac{c}{\varepsilon-\tau c^2}.
\]
Thus $\kappa$ diverges as $c\uparrow\cmax$.}

\emph{Slope.}
From~\eqref{eq:param},
\[
  \frac{dw}{dz} = -\frac{\operatorname{sech}^2 s}{1-\theta\tanh s} = -\frac{1-t^2}{1-\theta t}, \qquad t = \tanh s \in (-1,1).
\]
The maximum of $(1-t^2)/(1-\theta t)$ is attained at $t^* = \big(1-\sqrt{1-\theta^2}\big)/\theta$, where $1-\theta t^* = \sqrt{1-\theta^2}$, and its value is $2/\big(1+\sqrt{1-\theta^2}\big)$.
In dimensional form, {\color{burgersrevision}
$\max|u'|=c^2/\big(\varepsilon(1+\sqrt{1-\theta^2})\big)$.}
Near $w = -1$, set $\delta = 1+w = 1-t$. Then $dw/dz \simeq -2\delta/(1-\theta+\theta\delta)$, which changes from $O(1)$ to $0$ across a layer where $\delta = O(1-\theta)$, i.e.\ a layer of width $O(1-\theta)$ in $z$. Hence $\max|d^2w/dz^2| = O\big((1-\theta)^{-1}\big)$.

\emph{Small $\theta$.}
Inverting $z = s - \theta\ln\cosh s$ (with $z_0=0$) gives $s = z + \theta\ln\cosh z + O(\theta^2)$. Hence $w = -\tanh z - \theta\,\operatorname{sech}^2 z\,\ln\cosh z + O(\theta^2)$.